\documentclass[12pt,reqno]{amsart}
\usepackage{graphicx} % Required for inserting images
\usepackage[margin=2.5cm]{geometry}

\usepackage{graphicx} 
\usepackage[utf8]{inputenc}
\usepackage[english]{babel}
\usepackage[T1]{fontenc}
\usepackage{amssymb}
\usepackage{mathtools}
\usepackage{amsfonts}
\usepackage{tikz}
\usepackage{tikz-cd}
\usepackage{amsmath}
\usepackage{amsthm}
\usepackage{mathrsfs}
\usepackage{changepage}
\graphicspath{{images/}}
\usepackage{fancyhdr}
\usepackage{csquotes}
\usepackage{import}
\usepackage{xifthen}
\usepackage{pdfpages}
\usepackage{transparent}
\usepackage{tikz-cd}

\usepackage[style=numeric, sortcites=true]{biblatex}
\usepackage{hyperref}
\hypersetup{
	colorlinks=true,
	linkcolor=blue,
	citecolor=blue,
	urlcolor=blue,
	pdftitle={}
}

\newcommand{\RCD}{\mathrm{RCD}}

\newtheorem{theorem}{Theorem}  
\newtheorem{cor}[theorem]{Corollary}  % Corollary in the Intro
\theoremstyle{plain}
\newtheorem{thm}{Theorem}
\newtheorem{lemma}[thm]{Lemma}
\newtheorem{corollary}[thm]{Corollary}

\newtheorem{prop}[thm]{Proposition}

\theoremstyle{definition}
\newtheorem{definition}[thm]{Definition}

\newtheorem{remark}[thm]{Remark}
\newtheorem{exmp}[thm]{Example}

\numberwithin{equation}{section}
\numberwithin{thm}{section}

\usepackage{setspace}

\theoremstyle{remark} 
\newtheorem*{ack}{Acknowledgements}

\newcommand{\Ric}{\mathrm{Ric}}

\newcommand{\Lip}{\mathrm{Lip}}

\newcommand{\Dom}{\operatorname{Dom}}

\newcommand{\strong}{\operatorname{st}}
\newcommand{\weak}{\operatorname{wk}}
\newcommand{\abs}{\mathrm{abs}}

\begin{document}
\title[Convergence of form spectra]{Spectral convergence under a uniform lower sectional curvature bound}

\author{Fernando Galaz-García and Lewis Tadman}
\date{\today}
\address{Department of Mathematical Sciences, Durham University, United Kingdom}
\email{fernando.galaz-garcia@durham.ac.uk}
\email{lewis.tadman@durham.ac.uk}

%Abstract
\begin{abstract}
    We prove that the spectrum of the Hodge Laplacian acting on $p$-forms is continuous with respect to the Gromov--Hausdorff topology for non-collapsed sequences of closed Riemannian manifolds with a uniform lower sectional curvature bound. This removes the uniform upper bound assumption on the sectional curvature for such sequences. This gives an affirmative answer to a question of Lott. 
\end{abstract}

\maketitle

%SECTION: INTRODUCTION
\section{Introduction}
The study of sequences in the class $\mathcal{M}^{D}_{\kappa,v}(n)$ of closed Riemannian $n$-manifolds with a uniform lower sectional curvature bound $\kappa$, a uniform positive lower volume bound $v$, and a uniform upper diameter bound $D$ converging in the Gromov--Hausdorff topology has played a central role in Riemannian geometry over the last 30 years \cite{Gromov-precompactness-81, Grove-Petersen-manifoldsattheboundryofexistence-91, Petrunin--Lebedeva_24, Perelman-SCBB_2_94}. Spaces in the closure of $\mathcal{M}^{D}_{\kappa,v}(n)$ are examples of \emph{Alexandrov spaces}. These are metric generalisations of complete Riemannian manifolds with a uniform lower sectional curvature bound in the triangle comparison sense \cite{BGP_SCBB_1_92}. It is of interest to determine which geometric and analytic properties of sequences in $\mathcal{M}^{D}_{\kappa,v}(n)$ are continuous under Gromov--Hausdorff convergence, and which topological invariants stabilise in the tail of the sequence \cite{Kapovitch-stability-07, Otsu_Shioya_Riemm_structure_AlexSpaces_94, Perelman-SCBB_2_94, Shioya_convergence_01}.  In this paper, we focus our attention on the convergence of eigenvalues of the Hodge Laplacian acting on differential forms.  

In general, Alexandrov spaces are not Riemannian manifolds, and one cannot define objects such as differential forms or a Hodge Laplacian using a smooth structure, as in the Riemannian case. To overcome this problem, one may either use the Alexandrov structure \cite{Lott_eigenvalues_18}, or regard a given Alexandrov space, equipped with its canonical Hausdorff measure, as a non-collapsed RCD space \cite{Petrunin_11,Zhang_Zhu_10}, see \cite{Gigli-NSDGATP-18, Gigli_lectures_20}. In both situations, one must decide how to extend the exterior derivative to a closed operator since, for example, on a closed Alexandrov space $X$, this choice may result in distinct theories \cite[Theorem 4.5]{Tadman-Hodge-26}. In this paper, we  consider two (a priori) different extensions: the \emph{strong} and the \emph{weak}, see Section~\ref{Subsection: RCD construction} and Section~\ref{Subsection: Prelim-Lott}. Each one yields an associated abstract Hodge Laplacian acting on $p$-forms. For the strong extension, one may show that the Hodge Laplacians one obtains by considering a compact Alexandrov space on its own or as a non-collapsed RCD space are equivalent \cite[Theorem A]{Tadman-Hodge-26}. 
For an Alexandrov space in the closure of $\mathcal{M}^{D}_{\kappa,v}(n)$ the weak and the strong extensions agree, see Corollary \ref{cor:bilipschitz-manifold-domain}. 
One may further define a set analogous to the Sobolev space for $p$-forms on a smooth manifold and, using this set, define a Hodge Laplacian $\Delta_{H,p}$ \cite[Definition 6.4.19]{Gigli_lectures_20}. On a compact $n$-dimensional Alexandrov space, the strong Hodge Laplacian $\Delta_{G,p}^{\abs,\strong}$ and $\Delta_{H,p}$ have a discrete spectrum for all $p\in \{0,...,n\}$ \cite{Tadman-Hodge-26}.

On a fixed closed smooth $n$-manifold, $C^0$ convergence of Riemannian metrics implies convergence of the Hodge spectrum for all $p \in \{0,...,n\}$ \cite{Baker-Dodzuik-97, Dodziuk-82}. More generally, Fukaya proved that, for measured Gromov--Hausdorff convergent sequences of closed Riemannian manifolds with an upper diameter bound and uniformly bounded sectional curvature, the eigenvalues of the Laplacian on $0$-forms converge \cite{Fukaya_collapse_laplacian_87}. One may extend Fukaya's arguments to account for the convergence of the $p$-form spectrum for non-collapsed sequences satisfying a uniform two-sided sectional curvature bound and an upper diameter bound \cite[proof of Theorem 2.2]{Honda-mondino-26}. For $p\geq 1$, the corresponding statement for collapsing sequences is false in general, see \cite[Example 1.9]{Fukaya_collapse_laplacian_87}. For more on the spectrum of collapsing sequences, we refer the reader to \cite{Lott-02,Lott-spectrumoflap-04}.

Cheeger and Colding weakened Fukaya's assumption of uniformly bounded sectional curvature to a uniform lower Ricci curvature bound \cite{Cheeger-Colding-RicciIII-00}. Later on, Shioya removed the assumption of smoothness and showed for non-collapsed sequences of Alexandrov spaces with a uniform lower curvature bound and an upper diameter bound, the $0$-form spectrum converges \cite{Kuwae_Shioya_conv_spec_structures_03, Shioya_convergence_01}. Honda proved convergence of the $1$-form spectrum for non-collapsed sequences of Riemannian manifolds with uniform two-sided Ricci curvature bounds and a uniform upper diameter bound \cite{Honda_Spec_Ricci_17} and, more recently, removed the need for a uniform upper bound on the Ricci curvature \cite{Honda-convergence-2026}. In higher degrees, spectral convergence can fail even for non-collapsed sequences of Ricci-flat manifolds; see \cite[Example 3.16]{Honda_Spec_Ricci_17} for the case $p=2$. 
Here, in contrast to these results, we obtain the following theorem for convergence of the $p$-form spectrum for non-collapsed sequences of closed Riemannian $n$-manifolds with a uniform lower sectional curvature bound and a uniform upper diameter bound.

%Theorem: Convergence of form spectra
\begin{theorem}\label{Main Theorem}
    Let $(M_i,g_i)\rightarrow_{GH} (X,d)$ be a non-collapsed sequence of closed Riemannian $n$-manifolds with a uniform lower sectional curvature bound $\kappa$ and upper diameter bound $D$. Then, for all $p\in\{0,...,n\}$ and $k \in \mathbb{N}$, 
    $$
\lambda_{k}^p(M_i)\rightarrow \lambda_k^{p,\strong}(X),
    $$
    where $\lambda_k^{p,\strong}(X)$ is the $k$-th eigenvalue of the strong abstract Hodge Laplacian on $X$.
\end{theorem}

 Furthermore, using some of the ingredients of the proof of Theorem~\ref{Main Theorem}, namely Corollary~\ref{cor:bilipschitz-manifold-domain} and Theorem~\ref{Theorem: coexact convergence}, we obtain that for non-collapsed sequences of Riemannian manifolds with a uniform lower sectional curvature bound, the eigenvalues of the quotient Laplacian (introduced in \cite{Lott_eigenvalues_18}, and developed in \cite{Tadman-Hodge-26}) converge in both the strong and weak constructions, answering a question asked by Lott \cite[Remark 4.42]{Lott_eigenvalues_18}.

Lebedeva
\cite[Section~12.4]{Lebedeva2026} has also obtained an
affirmative answer to Lott's question using a different
approach. Her spectral convergence result is formulated
in terms of Lott's weak exterior complex and also allows
for sequences of Alexandrov spaces. In the setting of
Theorem~\ref{Main Theorem}, the strong and weak exterior complexes coincide,
as we show in Corollary~\ref{cor:bilipschitz-manifold-domain}.

Applying a standard argument using Gromov's precompactness theorem \cite{Gromov-precompactness-81}, one obtains a uniform lower bound on the first positive eigenvalue of all Riemannian manifolds in the class $\mathcal{M}^{D}_{\kappa,v}(n)$.

%Uniform lower bound on eigenvalues
\begin{cor}\label{Cor: Uniform first eigenvalue bound}
    Let $(M,g)$ be an $n$-dimensional closed Riemannian manifold with sectional curvature bounded below by $\kappa$, diameter bounded above by $D$ and volume bounded below by $v$. Then for every $0 \leq p\leq n$
    $$
\lambda_1^{p,+}\geq c(n,\kappa,p,D,v) >0,
    $$
    where $\lambda_1^{p,+}$ is the first positive eigenvalue of the Hodge Laplacian acting on $p$-forms. 
\end{cor}

% COMMENTS ON COROLLARY B
Corollary~\ref{Cor: Uniform first eigenvalue bound} was conjectured by Lott \cite{Lott-spectrumoflap-04} and Honda--Mondino \cite[Conjecture 5.5]{Honda-mondino-26}. The latter authors proved the result assuming the bi-Lipschitz stability of Gromov--Hausdorff convergent non-collapsed sequences of $n$-dimensional Alexandrov spaces with a uniform lower curvature bound \cite{Mohammad-Alattar, Lebedeva2026}. To prove Theorem~\ref{Main Theorem}, we also rely on this result. Our proof of Corollary~\ref{Cor: Uniform first eigenvalue bound}, however, differs from Honda and Mondino's. 

Theorem~\ref{Main Theorem} gives convergence to the spectrum of the strong abstract Hodge Laplacian on the limit space. The following corollary follows from the fact that the form domains of the strong abstract Hodge Laplacian and Hodge Laplacian $\Delta_{H,1}$ coincide on smoothable Alexandrov spaces in degree $1$, see Proposition~\ref{Prop:degree-one-form-domain}.

%Corolllary: Convergence of 1-form spectra for Gigli Laplacian
\begin{cor}\label{Corollary: 1-forms}
    Let $(M_i,g_i) \rightarrow_{\mathrm{GH}} (X,d)$ be a non-collapsed sequence of closed Riemannian $n$-manifolds, with a uniform lower sectional curvature bound $\kappa$. Let $\{ \lambda_k^1(M_i)\}_{k\geq 1}$ denote the $1$-form spectrum of $M_i$. Then 
    $$
    \lambda_k^{1}(M_i) \rightarrow \lambda_k^{1}(X),
    $$
    where $\lambda_k^{1}(X)$ is the $k$-th eigenvalue of the Hodge Laplacian. 
\end{cor}

The proof of Theorem~\ref{Main Theorem} can be broken down into several key steps, which we now outline. To prove the convergence, one can show two inequalities, comparing the approximating eigenvalues to the limit using a min-max argument, see for example \cite[Theorem 4.9]{Honda_Spec_Ricci_17}. This argument requires two parts: first, for a sequence of convergent forms, one must understand which domain the limit form is in. Second, given a form in the limit space, one must find a sequence of approximating forms along the given sequence. The latter is handled with the help of \cite[Theorem 4.3]{Eliptic_Honda_18}; however, the co-differential is not controlled. Thus, to get around this problem, we first prove the convergence result for coexact forms, subsequently extending to the full spectrum using a spectral decomposition, see \eqref{Equation: Spectral union}. A further observation is that, for convergent sequences in $\mathcal{M}_{\kappa,v}^D(n)$, the weak and strong extensions coincide, see Corollary~\ref{cor:bilipschitz-manifold-domain}. As the weak domain is defined via the weak Stokes identity, for a sequence of smooth forms, we use Stokes' equation and push this to the limit space, to show that the limiting form is in Lott's weak domain, and thus in the strong domain. We then prove a compactness theorem for sequences with a uniform $L^2$ bound on the forms' exterior derivative and their co-differentials, analogous to \cite[Proposition 4.8]{Honda_Spec_Ricci_17}. This ensures that one can find a strongly convergent subsequence, so the relevant properties pass to the limit. Combining these ideas, we prove convergence of coexact eigenvalues, and thus extend to eigenvalues of the abstract Laplacian. 

Our paper is organised as follows. Section~\ref{Section: Prelim}, discusses the preliminaries and background material. Section~\ref{Section: Identify the limit} determines which domain the limit of smooth forms along the sequence belongs to. Section~\ref{Section: Compacness} proves a Rellich-type compactness theorem for smooth forms and Section~\ref{Section: Kernel stability} ensures that sequences of coexact forms stay coexact in the limit. Section~\ref{Section: Proof of Main theorems} proves Theorem~\ref{Main Theorem} and Section~\ref{Section: Proof of corollaries} proves the Corollaries~\ref{Cor: Uniform first eigenvalue bound} and \ref{Corollary: 1-forms}.

%Acknowledgements
\begin{ack}
    The authors would like to thank Martin Kerin, Dan Disney and Mohammad Alattar for their discussions surrounding this work. They would further like to thank Shouhei Honda for their feedback and recommendation for Corollary~\ref{Cor: Mosco convergence}. 

    This work was carried out while both authors were participants in the Dual Trimester Program Geometric Statistics: Theory, Application, and Computation at the Hausdorff Research Institute for Mathematics (HIM), University of Bonn, funded by the Deutsche Forschungsgemeinschaft (DFG, German Research Foundation) under Germany's Excellence Strategy -- EXC-2047/2 -- 390685813. The authors thank HIM for its hospitality and excellent working conditions.

    The authors also acknowledge the support of COST Action CA24122 (mSPACE), supported by COST (European Cooperation in Science and Technology).
    
    An earlier version of this paper was circulated privately in early November 2026.
\end{ack}

%Section: Preliminaries
\section{Preliminaries}\label{Section: Prelim}

In this section, we will discuss some of the constructions and results needed for the rest of the paper. We assume the reader is familiar with the definitions and basic objects for both Alexandrov and RCD spaces. For the definition and properties of Alexandrov spaces, see \cite{BBI_course_on_metric_geometry_01}, and see \cite{Gigli_lectures_20} for more on RCD spaces. We will first describe the construction of $L^2$ $p$-forms for RCD spaces, and then Alexandrov spaces. We further state the relationship between these frameworks on an Alexandrov space. Lastly, we recall the definition and some results surrounding convergence of $p$-forms. Throughout, we assume that our spaces are connected.

%Prelim-Subsection: RCD Construction
\subsection{RCD Construction} \label{Subsection: RCD construction}
We assume that the reader is familiar with some of the basic concepts surrounding nonsmooth differential geometry, for example \cite{Gigli-NSDGATP-18, Gigli_lectures_20, Zhu-Thesis}. Let $(X,d,m)$ be a compact $\operatorname{RCD}(K,n)$ space. For each $p\geq0$, let $L^2(\Lambda^pT^*X)$ denote the space of $L^2$ $p$-forms on $X$ in the sense of Gigli \cite{Gigli_lectures_20}. Let $\operatorname{TestForm}^p(X)$ denote the space of test $p$-forms.

Recall that one can define a weak exterior derivative on the space $W^{1,2}_d(\Lambda^pT^*X)\subset L^2(\Lambda^pT^*X)$, where $w\in W^{1,2}_d(\Lambda^pT^*X)$ if there exists
$\eta\in L^2(\Lambda^{p+1}T^*X)$ such that $\eta$ is the weak exterior derivative of $w$, defined via a weak Stokes equation \cite[Definition 6.4.2]{Gigli_lectures_20}. In this case one writes $dw:=\eta.$ The operator
$d\colon W^{1,2}_d(\Lambda^pT^*X)\rightarrow L^2(\Lambda^{p+1}T^*X)$ is closed and we equip $W^{1,2}_d(\Lambda^pT^*X)$ with the norm $
\|w\|_{W^{1,2}_d}^2 := \|w\|_{L^2(\Lambda^pT^*X)}^2 + \|dw\|_{L^2(\Lambda^{p+1}T^*X)}^2$.

The \emph{strong exterior domain} is defined by closing test forms in the graph norm of $d$. Namely,
$$
H^{1,2}_d(\Lambda^pT^*X)
:=
\overline{\operatorname{TestForm}^p(X)}^{\,W^{1,2}_d}.
$$

% Definition: Gigli Differential
\begin{definition}
For $p=0,...,n$, define
$d^{\strong}_{G,p}\colon H^{1,2}_d(\Lambda^pT^*X)  \rightarrow L^2(\Lambda^{p+1}T^*X)$
by $d^{\strong}_{G,p} w:=dw$. Set $d^{\strong}_{G,-1}=0$, and $d^{\strong}_{G,n}=0$.
\end{definition}

Thanks to \cite[Section 6.4]{Gigli_lectures_20}, we have $d^{\strong}_{G,k+1} d^{\strong}_{G,k}=0$. Moreover, if $w\in H_d^{1,2}(\Lambda^kT^*X)$, then $dw \in H_d^{1,2}(\Lambda^{k+1}T^*X)$, see \cite[Proposition 6.4.5]{Gigli_lectures_20}. Thus one obtains the Hilbert complex
$$
0
\rightarrow
L^2(X)
\xrightarrow{d^{\strong}_{G,0}}
L^2(T^*X)
\xrightarrow{d^{\strong}_{G,1}}
L^2(\Lambda^2T^*X)
\xrightarrow{d^{\strong}_{G,2}}
\cdots
\xrightarrow{d^{\strong}_{G,n-1}}
L^2(\Lambda^nT^*X)
\rightarrow
0.
$$

For $p=0,...,n$, define $(d^{\strong}_{G,p-1})^*$ to be the Hilbert-space adjoint, with the convention $ (d^{\strong}_{G,-1})^*=0$.

% Definition: Gigli Abstract Laplacian
\begin{definition}
The \emph{strong abstract Hodge form in degree $p$} is
$$
Q^{\mathrm{\abs},\strong}_{G,p}(w)
:= \|d^{\strong}_{G,p}w\|_{L^2(\Lambda^{p+1}T^*X)}^2
+ \|(d^{\strong}_{G,p-1})^*w\|_{L^2(\Lambda^{p-1}T^*X)}^2,
$$
with form domain
\begin{align*}
\operatorname{Dom}(Q^{\mathrm{\abs},\strong}_{G,p})
&= \Dom\left(d_{G,p}^{\strong}\right)\cap
\operatorname{Dom}\big((d^{\strong}_{G,p-1})^*\big), \\
&= H^{1,2}_d(\Lambda^pT^*X)
\cap
\operatorname{Dom}\big((d^{\strong}_{G,p-1})^*\big).
\end{align*}
The associated non-negative self-adjoint operator, called the \textit{Gigli strong abstract Hodge Laplacian}, is denoted by $ \Delta^{\mathrm{\abs},\strong}_{G,p}.$
\end{definition}

We now recall Gigli's \emph{Hodge Laplacian}, as defined in \cite{Gigli-NSDGATP-18, Gigli_lectures_20}. This operator is associated to the same formal energy expression as the strong abstract Hodge Laplacian, but with form domain given by the test-form closure $ H^{1,2}_H(\Lambda^pT^*X)$.

Define
$$
W^{1,2}_H(\Lambda^pT^*X)
:=
W^{1,2}_d(\Lambda^pT^*X)
\cap
\operatorname{Dom}\big((d^{\strong}_{G,p-1})^*\big),
$$
equipped with the norm
$$
\|w\|_{W^{1,2}_H}^2
:=
\|w\|_{L^2(\Lambda^pT^*X)}^2
+
\|dw\|_{L^2(\Lambda^{p+1}T^*X)}^2
+
\|(d^{\strong}_{G,p-1})^*w\|_{L^2(\Lambda^{p-1}T^*X)}^2.
$$
Additionally, define $H^{1,2}_H(\Lambda^pT^*X) := \overline{\operatorname{TestForm}^p(X)}^{\,W^{1,2}_H}$.

Since convergence in $W^{1,2}_H$ implies convergence in $W^{1,2}_d$, one has
$$
H^{1,2}_H(\Lambda^pT^*X)
\subseteq
H^{1,2}_d(\Lambda^pT^*X) \cap 
\operatorname{Dom}\big((d^{\strong}_{G,p-1})^*\big).
$$
Hence $d^{\strong}_{G,p}w$ is well defined for every
$w\in H^{1,2}_H(\Lambda^pT^*X)$. Without an additional argument, it is not automatic that $H_H^{1,2}(\Lambda^pT^*X) = H^{1,2}_d(\Lambda^pT^*X) \cap \operatorname{Dom}\big((d^{\strong}_{G,p-1})^*\big)$, see Proposition~\ref{Prop:degree-one-form-domain}.

% Definition: Gigli Hodge Laplacian
\begin{definition}
The \emph{Gigli Hodge form} in degree $p$ is the quadratic form
$$
Q_{G,p}(w)
:=
\|d^{\strong}_{G,p}w\|_{L^2(\Lambda^{p+1}T^*X)}^2
+
\|(d^{\strong}_{G,p-1})^*w\|_{L^2(\Lambda^{p-1}T^*X)}^2,
$$
with form domain $\operatorname{Dom}(Q_{G,p}) := H^{1,2}_H(\Lambda^pT^*X)$. The associated non-negative self-adjoint operator, called \textit{Hodge Laplacian}, is denoted by $\Delta_{H,p}$.
\end{definition}

% Prelim-subsection: Alexandrov Framework
\subsection{Alexandrov Construction} \label{Subsection: Prelim-Lott}
Throughout, let $(X,d)$ be a compact $n$-dimensional Alexandrov space equipped with the Hausdorff measure $\mathcal{H}^n$. Recall that there exists a full-measure open set $X^*\subset X$ with a  Lipschitz manifold structure \cite{BGP_SCBB_1_92, Otsu_Shioya_Riemm_structure_AlexSpaces_94}. One may define a measurable Riemannian metric $g$ on $X^*$ inducing the original distance $d$ on $X^*$ and such that $\mathcal{H}^n= \mathrm{dvol}_g\bigr|_{X^*}$ \cite{Otsu_Shioya_Riemm_structure_AlexSpaces_94}. For $p=0,...,n$, let $\Omega^p_{L^2}(X)$ denote the Hilbert space of $L^2$ $p$-forms on $X^*$. We use the convention $\Omega^{-1}_{L^2}(X)=\Omega^{n+1}_{L^2}(X)=0.$ Lott defines $\Omega^p_{\operatorname{Lip}}(X)$ to be the space generated by expressions of the form $f_0\,df_1\cdots df_p$, with $f_0,...,f_p\in\operatorname{Lip}(X)$. These forms are viewed as locally $L^\infty$ forms on $X^*$ and one may define a homomorphism $\rho$ from $\Omega_{\Lip}^p(X)$ to the locally $L^\infty$ differential forms on $X^*$. Let $\mathcal O$ denote the flat orientation line bundle
of $X^*$, whose fibre at $x\in X^*$ is
$$
\mathcal O_x
:=H^n(X^*,X^*\setminus\{x\};\mathbb R).
$$
If $X^*$ is orientable, we fix an orientation and identify
$\mathcal O$ with the trivial line bundle. For $E\in\{\mathbb R,\mathcal O\}$, let $\Omega_{L^2}^k(X;E)$ denote the Hilbert space of $L^2$ $k$-forms on $X^*$ with coefficients in $E$. When $E=\mathcal O$, these are called twisted forms and when $E = \mathbb{R}$ we write $\Omega_{L^2}^k(X;\mathbb{R})= \Omega_{L^2}^k(X)$. For more details see \cite[Section 2.1]{Lott_eigenvalues_18}. 

In \cite[p. 4]{Lott_eigenvalues_18}, Lott assumes that finite-dimensional Alexandrov spaces are locally bi-Lipschitz equivalent to cones. This assumption may now be removed, due to \cite{Mohammad-Alattar}.

% Prelim-Alexandrov construction-subsubsection: Lott strong complex
\subsubsection{Lott's strong exterior complex}  The following approach is briefly mentioned in \cite[Remark 2.29]{Lott_eigenvalues_18} and developed further in \cite{Tadman-Hodge-26}. As in \cite{Lott_eigenvalues_18}, we suppress the notation of the homomorphism $\rho$.

%Definition : Lott strong derivative
\begin{definition} For $p=0,...,n-1$, a form $w\in\Omega^p_{L^2}(X)$ belongs to
$\operatorname{Dom}(d^{\strong}_{L,p})$ if there exist forms
$w_j\in\Omega^p_{\operatorname{Lip}}(X)$ and a form
$\eta\in\Omega^{p+1}_{L^2}(X)$ such that $w_j\rightarrow w$ in $\Omega^p_{L^2}(X)$, and $dw_j\rightarrow\eta$ in 
$\Omega^{p+1}_{L^2}(X)$. In this case, we define $d^{\strong}_{L,p}w:=\eta$. We set $d^{\strong}_{L,-1}=0, \ 
d^{\strong}_{L,n}=0$. In short, $\operatorname{Dom}(d^{\strong}_{L,p}) = \overline{\Omega^p_{\operatorname{Lip}}(X)}
^{\,\|\cdot\|_{L^2}+\|d(\cdot)\|_{L^2}}$.
\end{definition}
The operator $d^{\strong}_{L,p}$ is closed and, as $d^2=0$ on Lipschitz forms, the identity passes to the graph closure, and therefore $d^{\strong}_{L,p+1}d^{\strong}_{L,p}=0$ on $\Dom(d_{L,p}^{\strong})$. We consider the following Hilbert complex
$$
0
\rightarrow
\Omega^0_{L^2}(X)
\xrightarrow{d^{\strong}_{L,0}}
\Omega^1_{L^2}(X)
\xrightarrow{d^{\strong}_{L,1}}
\Omega^2_{L^2}(X)
\xrightarrow{d^{\strong}_{L,2}}
\cdots
\xrightarrow{d^{\strong}_{L,n-1}}
\Omega^n_{L^2}(X)
\rightarrow
0.
$$
For $p=0,...,n$, define $(d^{\strong}_{L,p-1})^*$ as the Hilbert-space adjoint, with the convention $
(d^{\strong}_{L,-1})^*=0$.

%Definition: Lott strong abstract Laplacian
\begin{definition}
The \emph{strong abstract Hodge form} in degree $p$ is
$$
Q^{\mathrm{\abs},\strong}_{L,p}(w)
:=
\|d^{\strong}_{L,p}w\|_{\Omega^{p+1}_{L^2}(X)}^2
+
\|(d^{\strong}_{L,p-1})^*w\|_{\Omega^{p-1}_{L^2}(X)}^2,
$$
with form domain
$\operatorname{Dom}(Q^{\mathrm{\abs},\strong}_{L,p}) = \operatorname{Dom}(d^{\strong}_{L,p}) \cap \operatorname{Dom}\big((d^{\strong}_{L,p-1})^*\big)$.
The associated non-negative self-adjoint operator, called \textit{Lott's strong abstract Hodge Laplacian}, is denoted by $\Delta^{\mathrm{\abs},\strong}_{L,p}$.
\end{definition}

% Prelim-Alexandrov construction-subsubsection: Lott weak complex
\subsubsection{Lott's weak exterior complex} We now turn our attention to the weak extension setup. We will give the definitions, and some results in this setting. For more details, see \cite[Section 2]{Lott_eigenvalues_18}.

%Definition : Lott weak derivative
\begin{definition}
Let $p=0,...,n-1$. A form $w\in\Omega^p_{L^2}(X)$ belongs to $\operatorname{Dom}(d^{\weak}_{L,p})$ if there exists a form $\eta\in\Omega^{p+1}_{L^2}(X)$ such that for every twisted Lipschitz test form $\phi\in\Omega^{n-p-1}_{\operatorname{Lip}}(X;O),$ one has the weak Stokes identity
$$
\int_{X^*}
\left(
d\phi\wedge w
+
(-1)^{n-p-1}\phi\wedge\eta
\right)
=0.
$$
In this case $\eta$ is uniquely determined, and we define $d^{\weak}_{L,p}w:=\eta.$
\end{definition}

The operator
$$
d^{\weak}_{L,p}\colon
\operatorname{Dom}(d^{\weak}_{L,p})
\subset
\Omega^p_{L^2}(X)
\rightarrow
\Omega^{p+1}_{L^2}(X),
$$
is closed \cite[Lemma 2.16]{Lott_eigenvalues_18} and we set $d^{\weak}_{L,-1}=0, \ d^{\weak}_{L,n}=0$. For each $p=0,...,n$, the Hilbert-space adjoint of the differential is denoted $(d^{\weak}_{L,p-1})^*$. Hence, one obtains a Hilbert complex
$$
0
\rightarrow
\Omega^0_{L^2}(X)
\xrightarrow{d^{\weak}_{L,0}}
\Omega^1_{L^2}(X)
\xrightarrow{d^{\weak}_{L,1}}
\Omega^2_{L^2}(X)
\xrightarrow{d^{\weak}_{L,2}}
\cdots
\xrightarrow{d^{\weak}_{L,n-1}}
\Omega^n_{L^2}(X)
\rightarrow
0.
$$

%Definition: Lott weak abstract Hodge Laplacian
\begin{definition}
The \emph{weak abstract Hodge form} in degree $p$ is the quadratic form
$$
Q^{\mathrm{\abs},\weak}_{L,p}(w)
:=
\|d^{\weak}_{L,p}w\|_{\Omega^{p+1}_{L^2}(X)}^2
+
\|(d^{\weak}_{L,p-1})^*w\|_{\Omega^{p-1}_{L^2}(X)}^2,
$$
with form domain
$\operatorname{Dom}(Q^{\mathrm{\abs},\weak}_{L,p}) := \operatorname{Dom}(d^{\weak}_{L,p}) \cap \operatorname{Dom}\big((d^{\weak}_{L,p-1})^*\big)$. The associated non-negative self-adjoint operator, which we term \textit{Lott's weak abstract Hodge Laplacian}, is denoted by $\Delta^{\mathrm{\abs},\weak}_{L,p}$.
\end{definition}

%Prelim-Subsection: Lott meets Gigli
\subsection{Lott meets Gigli}
 We now fix a closed $n$-dimensional Alexandrov space $(X,d)$ with curvature bounded below by $\kappa$. One may view this metric space as an Alexandrov space, or, when equipped with its canonical Hausdorff measure $\mathcal{H}^n$ as an $\RCD((n-1)\kappa, n)$ space \cite{Petrunin_11, Zhang_Zhu_10}. In either setting, one must make a choice of how to extend the exterior derivative to a closed operator. The following theorems from \cite[Theorem A]{Tadman-Hodge-26} identify the strong exterior differentials and the associated abstract Hodge Laplacians in the two frameworks.

%Theorem: Identification between Lott and Gigli framework
\begin{thm}[\protect{\cite[Theorem A and Proposition 3.10]{Tadman-Hodge-26}}]\label{Theorem: Lott-Gigli identification}
   Let $(X,d)$ be a closed $n$-dimensional Alexandrov space. Then, for every $p=0,...,n$, there is a unitary isomorphism $I_p \colon L^2(\Lambda^pT^*X)\rightarrow \Omega_{L^2}^p(X)$ such that
$$
I_p\Delta_{G,p}^{\abs,\strong} = \Delta_{L,p}^{\abs,\strong} I_{p},
$$ 
with $I_p\bigl(H_d^{1,2}(\Lambda^pT^*X)\bigr) = \Dom(d^{\mathrm{st}}_{L,p})$, $I_p\operatorname{Dom} (\Delta^{\mathrm{\abs,\strong}}_{G,p})=\operatorname{Dom}(\Delta^{\mathrm{\abs,\strong}}_{L,p})$ and 
$$
d_{L,p}^{\strong}(I_p(w))=I_{p+1}(d_{G,p}^{\strong} w),
$$
for all $w\in H_d^{1,2}(\Lambda^pT^*X)$.
\end{thm}
One can further derive the following properties of the operators defined in Subsections~\ref{Subsection: RCD construction} and \ref{Subsection: Prelim-Lott}.

%Theorem: Properties of Lott and Gigli framework
\begin{thm}[\protect{\cite[Theorem E and Corollaries F and G]{Tadman-Hodge-26}}]
    Let $(X,d,\mathcal{H}^n)$ be a closed $n$-dimensional Alexandrov space. Then, for all $p\in\{0,...,n\}$, the following assertions hold: 
    \begin{enumerate}
        \item[(1)] The operators $\Delta_{G,p}^{\abs,\strong}$ and $\Delta_{L,p}^{\abs,\ell}$ have a discrete spectrum, for $\ell\in\{\weak,\strong\}$.
        \item[(2)] The operator $\Delta_{H,p}$ has a discrete spectrum. 
    \end{enumerate}
\end{thm} 

Given a non-collapsed sequence of closed Riemannian $n$-manifolds with a uniform lower sectional curvature bound, it will be useful to relate the limit of the sequence to the tail. Perelman's stability theorem provides homeomorphisms between an approximating manifold sufficiently far in the sequence and the limit space \cite{Perelman-SCBB_2_94, Kapovitch-stability-07}. The following theorem upgrades this to a bi-Lipschitz equivalence.

%Theorem: Bilipschitz stability theorem
\begin{thm}[\cite{Mohammad-Alattar, Lebedeva2026}]\label{Theorem: BL stability}
    Let $\{(M_i,g_i)\}_i$ be a non-collapsed sequence of closed Riemannian $n$-manifolds with a uniform lower sectional curvature bound converging to $(X^n,d)$ in the Gromov--Hausdorff topology. Fix $i_0$ sufficiently large. Then there exists uniform $L$ bi-Lipschitz maps $F_i\colon M_{i_0}\rightarrow M_i$, $F\colon M_{i_0}\rightarrow X$, and isometric embeddings into a common compact metric space $(Z,d_Z)$ that realise the Gromov--Hausdorff convergence, that is $\epsilon_i := \sup_{x\in M_{i_0}} d_Z(F_i(x),F(x)) \rightarrow 0$.
\end{thm}

%Subsection: Convergence of forms 
\subsection{Convergence of forms}

In this subsection, we state some of the relevant properties and theorems regarding convergence of forms along Gromov--Hausdorff sequences. A problem which one faces when defining convergence of forms is comparing different forms in different Hilbert spaces. Kuwae and Shioya introduced a framework to discuss convergence across varying Hilbert spaces and for Mosco convergence of quadratic forms  \cite{Kuwae_Shioya_conv_spec_structures_03}. Honda then extended and developed the theory surrounding convergence of tensors along Gromov--Hausdorff convergent sequences, by using test tensors constructed from distance functions. For a more in-depth discussion, see \cite{Honda-15, Honda_Spec_Ricci_17, Honda-orientablility, Eliptic_Honda_18}. Throughout, we let $(M_i,g_i,\nu_i)\longrightarrow_\mathrm{mGH}(X,d,\nu)$ be a non-collapsed convergent sequence of closed $n$-dimensional Riemannian manifolds satisfying $\Ric_{g_i}\geq \kappa g_i$ for some $\kappa \in\mathbb{R}$, where $\nu_i$ is the normalised volume measure. For $x\in X$ and $x_i\in M_i$, set $r_x:=d_X(x,\cdot)$ and $r_{x_{i}} := d_{M_i}(x_{i}, \cdot)$.

%Defintion: Weak convergence
\begin{definition}[{\cite[Definition 1.1 (W)]{Honda-15}}]
Let $1<p<\infty$, $r,s\in\mathbb{Z}_{\geq 0}$, and $T_i \in L^p(T^r_sM_i)$, $T\in L^p(T^r_sX)$. We say that $T_i$ \emph{converges weakly} in $L^p$ to $T$ if $\sup_i \|T_i\|_{L^p}<\infty$,
and, for every $z_i \in M_i \rightarrow z \in X$, $x_{j,i}\to x_j$, $j=1,...,r+s$, and every $\rho>0$,
\begin{equation}\label{Equation: weak convergence condition}
    \lim_{i\to\infty}
    \int_{B_\rho(z_i)}
    \left\langle
    T_i,\,
    \bigotimes_{j=1}^{r}\nabla r_{x_{j,i}}
    \otimes
    \bigotimes_{j=r+1}^{r+s}dr_{x_{j,i}}
    \right\rangle
    d\nu_i
    =
    \int_{B_\rho(z)}
    \left\langle
    T,\,
    \bigotimes_{j=1}^{r}\nabla r_{x_j}
    \otimes
    \bigotimes_{j=r+1}^{r+s}dr_{x_j}
    \right\rangle
    d\nu .
\end{equation}
\end{definition}
Condition \eqref{Equation: weak convergence condition} asks for 
$$
\langle T_i,\, \bigotimes_{j=1}^{r}\nabla r_{x_{j,i}}
\otimes \bigotimes_{j=r+1}^{r+s} dr_{x_{j,i}} \rangle \rightarrow \langle T,\, \bigotimes_{j=1}^{r}\nabla r_{x_j} \otimes \bigotimes_{j=r+1}^{r+s}dr_{x_j} \rangle
$$
in the sense of Honda \cite[Definition 2.12]{Eliptic_Honda_18}. Honda further defines strong convergence, and proves the following characterisation thereof, which we will take as the definition. 

%Definition: Strong convergence
\begin{definition}[{\cite[Proposition 3.66]{Honda-15}}]
Let $1<p<\infty$, $r,s\in\mathbb{Z}_{\geq 0}$, and $T_i\in L^p(T^r_sM_i)$, $T\in L^p(T^r_sX)$. Then $T_i$ \emph{converges strongly} in $L^p$ to $T$ if and only if the following two conditions hold:
\begin{enumerate}
    \item[(1)] $\limsup_{i\to\infty}
\|T_i\|_{L^p(T^r_sM_i)}
\leq
\|T\|_{L^p(T^r_sX)}$,
\item[(2)] $T_i$ converges weakly in $L^p$ to $T$.
\end{enumerate}
\end{definition}

We regard $L^2$-forms as alternating covariant tensors, and use the definitions above of weak and strong convergence for these objects, see \cite[Section 3.2]{Gigli_lectures_20}. We now recall some theorems we will use in subsequent arguments. We first state the following weak-strong pairing.

%Propostion: Strong and weak pairing
\begin{prop}[{cf.\ \cite[Propositions 3.48 and 3.61]{Honda-15}}]
Assume $\alpha_i\in L^2(\Lambda^pT^*M_i)\rightharpoonup \alpha \in L^2(\Lambda^pT^*X)$ weakly in $L^2$, and $\beta_i\in L^2(\Lambda^l T^*M_i) \rightarrow \beta \in L^2(\Lambda^lT^*X)$ strongly in $L^2$. Then the following assertions hold:
    \begin{enumerate}
        \item[(1)] If $p=l$, 
        $$
        \lim_{i\rightarrow \infty} \int_{M_i}\langle \alpha_i,\beta_i\rangle \ d\nu_i = \int_X \langle \alpha,\beta\rangle \ d\nu.
        $$
        \item[(2)] If $\beta\in L^\infty(\Lambda^lT^*X)$ and $\sup_i ||\beta_i||_{L^\infty} < \infty$, then 
        \begin{enumerate}
            \item[(a)] For $p+l\leq n$,
        $$
        \alpha_i \wedge \beta_i \rightharpoonup \alpha\wedge\beta
        $$
        in $L^2$.
        \item[(b)] For $p=l$,
        $$\langle\alpha_i,\beta_i\rangle \rightharpoonup \langle \alpha,\beta\rangle.
        $$
        \end{enumerate} 
    \end{enumerate}
\end{prop}

The first assertion above is \cite[Proposition 3.61]{Honda-15}, specialised to the $L^2$ setting. The second assertion, whilst not directly stated in \cite{Honda-15}, is a combination of \cite[Proposition 3.69, Proposition 3.48 and Corollary 3.49]{Honda-15}. In (2) above, if one further assumes that the $\alpha_i$'s converge strongly, then one can upgrade the conclusion to strong convergence in $L^2$, see \cite[Proposition 3.70]{Honda-15}. We can use this in the following example of strong convergence which we will use later in the paper.

%Example: Strong convergence of distance wedges
\begin{exmp}
     If $x_{a,i}\in M_i \rightarrow x_a\in X$, for $a=1,...,p$, then
    $$
dr_{x_{1,i}} \wedge ... \wedge dr_{x_{p,i}} \rightarrow dr_{x_{1}} \wedge ... \wedge dr_{x_{p}}
    $$
    strongly in $L^2$. This follows from \cite[Proposition 3.44]{Honda-15}, and the discussion above.
\end{exmp}

Honda also formulates weak and strong convergence at a point $z \in X$, see \cite[Definition 3.42/Definition 3.43]{Honda-15}. If the approximating $L^2$ forms are uniformly bounded in the $L^2$-norm, then weak convergence almost everywhere implies weak convergence everywhere, which further gives weak convergence in $L^2$, see \cite[Corollary 3.49/Definition 1.1(W)]{Honda-15}. Further, one has an analogous statement for strong convergence, see \cite[Corollary 3.46/Proposition 3.69]{Honda-15}. However, in this case, one requires a uniform bound in the $L^\infty$-norm of both the approximating forms and the limit. To obtain weak convergence almost everywhere, one can use a rectifiable coordinate system associated with the approximating sequence, see \cite[Definition 2.13]{Honda-15}. If one has such a system, then the following result is available. 

%Proposition: Rectifiable coordinate system proposition
\begin{prop}[{\cite[Proposition 3.71 with Corollary 3.49]{Honda-15}}]
\label{prop:coordinate-convergence}
Let $w_i\in L^2(\Lambda^pT^*M_i)$ and $w\in L^2(\Lambda^pT^*X)$, with $\sup_i\|w_i\|_{L^2}<\infty$. Let $\{(C_j,\varphi_j)\}_j$ be a rectifiable coordinate system of $X$ associated with $\{(M_i,g_i)\}_i$, in the sense of \cite[Definition 2.13]{Honda-15}. Assume that
$$
\left\langle w_i, d\varphi_{j,a_1,i}\wedge\cdots\wedge d\varphi_{j,a_p,i}
\right\rangle \rightarrow \left\langle w, d\varphi_{j,a_1,\infty} \wedge\cdots\wedge d\varphi_{j,a_p,\infty} \right\rangle
$$
weakly at $\nu$-almost every point of $C_j$, in Honda's local sense, for every $j$ and every $1\leq a_1<\cdots<a_p\leq n$. Then $w_i\rightharpoonup w$ weakly in $L^2$.
\end{prop}

We end this subsection with two further results from \cite{Eliptic_Honda_18} and \cite{Honda-15}. The first states that for every $p$-form in the strong exterior domain, we can find smooth approximations that, up to a subsequence, converge to the original form strongly in $L^2$, and their derivatives also converge strongly in $L^2$. This fact will be important in the proofs of Theorem~\ref{Theorem: coexact convergence}. The second is a weak sequential compactness result, asserting that we can always find a subsequence of $L^2$-bounded $p$-forms such that this subsequence converges weakly in $L^2$.

%Theorem: Honda recovery Theorem
\begin{thm}[{\cite[Theorem 4.3]{Eliptic_Honda_18}}] \label{thm:recovery-forms} 
Let $p\in\{0,...,n\}$ and let $w\in H_d^{1,2}(\Lambda^pT^*X) =\operatorname{Dom} (d^{\mathrm{st}}_{G,p})$. Then there exist a subsequence $(i_j)_j$ and smooth forms $w_{i_j}\in C^\infty(\Lambda^pT^*M_{i_j})$ such that $w_{i_j}\to w$ and $dw_{i_j}\to d^{\mathrm{st}}_{G,p}w$ strongly in $L^2$.
\end{thm}

%Proposition: Honda weak compactness property
\begin{prop}[{\cite[Proposition 3.50]{Honda-15}}]
\label{prop:weak-sequential-compactness}
Let $p\in\{0,...,n\}$, and let
$w_i \in L^2(\Lambda^pT^*M_i)$ satisfy $\sup_i\|w_i\|_{L^2}<\infty$. Then there exist a subsequence $(i_j)_j$ and a form $w\in L^2(\Lambda^pT^*X)$ such that $w_{i_j} \rightharpoonup w$ weakly in $L^2$.
\end{prop}

%SECTION : Identifying the limit domain
\section{Identifying the limit domain}\label{Section: Identify the limit}

This section is dedicated to proving Lemma~\ref{Lemma: sequential-moving-stokes}, identifying the domain of a limit of smooth forms converging along a non-collapsed sequence of closed Riemannian manifolds with a uniform lower sectional curvature bound. We first show that for such sequences, the strong and weak domains in the limit space coincide. One of the main tools used throughout the paper is the Hodge star map. However, for us to use this we must assume that our spaces are orientable. For a non-orientable space, we lift to the orientable double covers \cite{Brenda_Brue_Pigati_24, Harvey_Searle_orientation_17}, which preserve the lower curvature bound. Note that we need to know that convergent sequences downstairs lift to sequences that converge to the lifted limit object in the double cover. This is what Lemma~\ref{Lemma: Convergence of forms in covers} addresses. As the Hodge star identity on a fixed space is a useful way of translating problems from wedges to inner products, we wish to prove that given a weakly (or strongly) convergent sequence of forms, if we apply the respective Hodge star on each form on each manifold in the sequence, these also converge. This is stated in Lemma~\ref{Lemma: Hodge star convergence}. We then prove Lemma~\ref{Lemma: sequential-moving-stokes}, and apply a result of Honda to obtain Corollary~\ref{cor: Honda adaptation}.

%Lemma: Bilip invarience 
\begin{lemma}
\label{lem:bilipschitz-invariance}
Let $X$ and $Y$ be closed $n$-dimensional Alexandrov spaces, and let $h\colon X\rightarrow Y$ be a $C$-bi-Lipschitz homeomorphism. Then, for every
$p\in\{0,...,n\}$, pull-back induces a bounded isomorphism $h^*\colon \Omega^p_{L^2}(Y)\rightarrow\Omega^p_{L^2}(X)$.
Moreover, for every $\ell\in\{\mathrm{st},\mathrm{wk}\}$, 
$$
h^*\bigl(\Dom(d^\ell_{L,p,Y})\bigr) = 
\Dom(d^\ell_{L,p,X})
$$
and $ d^\ell_{L,p,X}h^* = h^*d^\ell_{L,p,Y}$ on $\operatorname{Dom}(d^\ell_{L,p,Y})$.
\end{lemma}

\begin{proof}
Let $X^*\subset X$ and $Y^*\subset Y$ be open, full-measure Lipschitz manifolds, and set $X_0:=X^*\cap h^{-1}(Y^*)$, and
$Y_0:=h(X_0) = h(X^*)\cap Y^*.$ Since $h$ is a bi-Lipschitz homeomorphism, the sets $X\setminus X_0$ and $Y \setminus Y_0$ have zero Hausdorff measure. By \cite[Remark~2.14]{Lott_eigenvalues_18}, it suffices to work on $X_0$ and $Y_0$. The claim on the map $h^*$ and the second part of the statement regarding the weak extension follow from the proof of \cite[Lemma 4.2]{Lott_eigenvalues_18}. Thus, we need only consider the strong extension. The pull-back maps $\Omega_{\Lip}^p(Y)$ to $\Omega_{\Lip}^p(X)$ bijectively. Indeed,
$$
h^*\bigl(
f_0\,df_1\wedge\cdots\wedge df_p
\bigr)
=
(f_0\circ h)\,
d(f_1\circ h)\wedge\cdots\wedge d(f_p\circ h),
$$
and composition with a bi-Lipschitz map preserves globally Lipschitz
functions. On Lipschitz forms, the almost everywhere chain rule gives $d\,h^*=h^*d$.

Now, let $w\in\operatorname{Dom}(d^{\mathrm{st}}_{L,p,Y})$ and choose
$w_j\in\Omega_{\mathrm{Lip}}^p(Y)$ such that $w_j\rightarrow w$
and $dw_j\rightarrow d^{\mathrm{st}}_{L,p,Y}w$ strongly in $L^2$. Since the pull-back is bounded in degrees $p$ and $p+1$, $h^*w_j\rightarrow h^*w$ and $d(h^*w_j)=h^*(dw_j)
\rightarrow h^*\bigl(d^{\mathrm{st}}_{L,p,Y}w\bigr)$ strongly in $L^2$. Hence $h^*w\in\operatorname{Dom}(d^{\mathrm{st}}_{L,p,X})$ and $d^{\mathrm{st}}_{L,p,X}(h^*w) = h^*\bigl(d^{\mathrm{st}}_{L,p,Y}w\bigr)$.
Applying the same argument to $h^{-1}$ proves
$$
h^*\Dom(d^{\strong}_{L,p,Y})
=
\Dom(d^{\strong}_{L,p,X}).
$$
\end{proof}

%Corollary: Bilip to closed manifold
\begin{corollary}
\label{cor:bilipschitz-manifold-domain}
Let $(X,d)$ be a closed $n$-dimensional Alexandrov space. If $X$ is bi-Lipschitz homeomorphic to a closed smooth Riemannian manifold $(M,g)$, then for every $p\in\{0,...,n\}$,
$$
\Dom(d^{\strong}_{L,p})
=
\Dom(d^{\weak}_{L,p})
$$
and $d^{\strong}_{L,p} = d^{\weak}_{L,p}$ on this common domain.
\end{corollary}

\begin{proof}
On a closed smooth Riemannian manifold, it follows from the definitions and Stokes' theorem that
$$
d_{\min,p}\subseteq d^{\mathrm{st}}_{L,p}\subseteq d_{\max,p}
\ \text{ and } \ 
d_{\min,p}\subseteq d^{\mathrm{wk}}_{L,p}\subseteq d_{\max,p},
$$
where $d_{\min,p}, d_{\max,p}$ are the minimal and maximal closed extensions of $d$ on $(M,g)$. Since a closed Riemannian manifold is complete, Gaffney's theorem~\cite{Gaffney-54} gives $d_{\min,p}=d_{\max,p}$. Consequently, $d^{\mathrm{st}}_{L,p}=d^{\mathrm{wk}}_{L,p}$. Applying Lemma~\ref{lem:bilipschitz-invariance} finishes the proof.
\end{proof}

%Lemma: Convergence in cover sequence
\begin{lemma} \label{Lemma: Convergence of forms in covers}
Let $(M_i,g_i)\rightarrow_{\mathrm{GH}}X$ be a non-collapsed sequence of closed
Riemannian $n$-manifolds satisfying $\sec_{g_i}\geq\kappa$, and equip all
spaces with their normalised measures. Suppose that $X$ is non-orientable. For all sufficiently large $i$, let $\pi_i\colon \widehat M_i\rightarrow M_i$
and $\pi \colon \widehat X\rightarrow X$ be the orientable double covers, and denote their deck involutions by $\tau_i$ and $\tau$, respectively. Let $w_i\in L^2(\Lambda^pT^*M_i)$ and $w\in L^2(\Lambda^pT^*X)$. If $w_i\to w$ weakly (respectively, strongly) in $L^2$, then after possibly passing to a subsequence $\pi_i^*w_i\rightarrow\pi^*w$ weakly (respectively, strongly) in $L^2$ on the orientable covers.
\end{lemma}

% PROOF
\begin{proof}
We first prove weak convergence, and then upgrade this to strong convergence. Perelman's stability theorem implies that $M_i$ is non-orientable for sufficiently large $i$ \cite{Perelman-SCBB_2_94, Kapovitch-stability-07}. By \cite[Theorem 4.2]{Brenda_Brue_Pigati_24}, one has $(\widehat M_i,\tau_i)\rightarrow_{eGH}(\widehat X,\tau)$, and for $\widehat{y_i}\rightarrow \widehat{y}$ we have $\pi_i(\widehat{y_i}) \rightarrow \pi(\widehat{y})$. Now, let $x\in X^*$ and define $\hat{x} \in \hat{X}$ via $\pi(\hat{x})=x$. Choose $\hat{x}_i\in \hat{M_i}$ be the points such that $\hat{x}_i\rightarrow \hat{x}$ and set $x_i := \pi_i(\hat{x}_i)$.  There exists some uniform $R>0$ sufficiently small such that the covering maps $\pi_i,\pi$ are isometries on $B_{2R}(\hat{x_i})$ and $B_{2R}(\hat{x})$ respectively. Indeed, as 
$$
d_{\widehat{M_i}}(\widehat{x_i},\tau_i\widehat{x_i}) \rightarrow d_{\widehat{X}}(\widehat{x},\tau \widehat{x}) >0,
$$
one can find such an $R>0$. Choose a sufficiently good strainer $(a_1,b_1),...,(a_n,b_n)$ at $x$ with $a_j,b_j\in B_{\frac{R}{2}}(x)$ for each $j=1,...,n$. For $0<r<\frac{R}{2}$ sufficiently small, 
$$
\phi= (d_X(a_1,\cdot),...,d_X(a_n,\cdot)),
$$
is a bi-Lipschitz chart on $B_{r}(x)$ \cite[Theorem 9.4]{BGP_SCBB_1_92}. Lift $a_j$ to $\hat{a}_j$, where $\pi|_{B_{R/2}(\hat{x})}(\hat{a}_j) = a_j$. We can find $\hat{a}_{j,i}\in\hat{M}_i$ such that $\hat{a}_{j,i}\rightarrow \hat{a}_j$ and since distance functions converge, for large $i$, $\hat{a}_{j,i}\in B_R(\hat{x}_i)$. Defining $a_{j,i} := \pi_i(\hat{a}_{j,i})$, then $a_{j,i} \in B_R(x_i)$ and $a_{j,i} \rightarrow a_j$. As there are finitely many strainer points, these properties hold for sufficiently large $i$. 

Set $\phi_{j,i}:=d_{M_i}(a_{j,i},\cdot)$, and $\widehat{\phi}_{j,i}:=d_{\widehat M_i}(\widehat{a}_{j,i},\cdot)$. For all sufficiently large $i$, the restriction $\pi_i\colon B_{2R}(\widehat x_i)\to B_{2R}(x_i)$ is an isometry and $\widehat a_{j,i}\in B_R(\widehat x_i)$. Hence $\widehat{\phi}_{j,i}=\phi_{j,i}\circ\pi_i$ on $B_{2R}(\widehat x_i)$, and consequently $d\widehat{\phi}_{j,i}=\pi_i^*(d\phi_{j,i})$ almost everywhere on $B_{2R}(\widehat x_i)$. Thanks to \cite[Proposition 3.44]{Honda-15}, the differentials converge strongly, so the lifted strainer charts form an associated coordinate system, in the sense of \cite[Definition 2.13]{Honda-15}. For every multi-index $K:= (k_1,...,k_p) \in \{1,...,n\}^p$, define $f_{K,i} := \langle w_i, d\phi_{k_1,i} \otimes ... \otimes d\phi_{k_p,i}\rangle$ and $f_K:= \langle w,d\phi_{k_1} \otimes ... \otimes d\phi_{k_p}\rangle$. As $w_i \rightharpoonup w$ weakly, by definition we have $f_{K,i}\rightarrow f_K$ \cite[Definition 3.42]{Honda-15}. Consider $f_{K,i} \circ \pi_i = \langle \pi_i^*w_i, d\hat{\phi}_{k_1,i} \otimes ... \otimes d\hat{\phi}_{k_p,i}\rangle $. Since $\pi_i$ and $\pi$ are local isometries on $B_{\rho}(\hat{x}_i)$ and $B_{\rho}(\hat{x})$ respectively, for $\rho >0$, sufficiently small, on this ball $f_{K,i} \circ \pi_i  \rightarrow f_K \circ \pi$. As the strainer charts cover $\hat{X}$ almost everywhere, using \cite[Proposition 3.71]{Honda-15}, we have $\pi_i^*w_i \rightharpoonup\pi^* w$ almost everywhere. Finally, applying \cite[Corollary 3.49]{Honda-15} gives us weak convergence everywhere.

Assuming now that $w_i\rightarrow w$ strongly. Since $\pi_i$ and $\pi$ are local isometries, we have 
$$
||\pi^*_iw_i||_{L^2(\hat{\nu_i})} = ||w_i||_{L^2(\nu_i)}.
$$
Using \cite[Proposition 3.66]{Honda-15}, and the weak argument above, one obtains $\pi_i^*w_i \rightarrow \pi^* w$ strongly. 
\end{proof}

%Lemma: Hodge star convergence along a sequence
\begin{lemma}\label{Lemma: Hodge star convergence}
Let $(M_i,g_i) \rightarrow_{GH} (X,d)$ be a non-collapsed sequence of $n$-dimensional, closed, orientable Riemannian manifolds with a uniform lower sectional curvature bound $\kappa$. Assume that $\beta_i \rightarrow\beta$ weakly (respectively, strongly) in $L^2$, where $\beta_i \in L^2(\Lambda^pT^*M_i)$ and $\beta \in L^2(\Lambda^pT^*X)$. Then, after possibly passing to a subsequence, $*_i\beta_i\rightarrow*\beta$ weakly (respectively, strongly) in $L^2$.
\end{lemma}

% PROOF
\begin{proof}
By Perelman's stability theorem, all spaces $M_i$ in the tail of the sequences are homeomorphic. Thus, we fix a common orientation on them, and let $v_i$ denote the corresponding unit volume form on $M_i$. Then, possibly passing to a subsequence, by \cite[Theorem 6.8]{Honda-orientablility}, there exists a unit orientation form $v\in L^\infty(\Lambda^nT^*X)$ such that $v_i\rightarrow v$ strongly in $L^q$ for every $1<q<\infty$, with $|v_i|=|v|=1$ almost everywhere. We first show that $*_i\beta_i\rightharpoonup *\beta$ weakly in $L^2$.

Let $z_{\ell,i}\in M_i\rightarrow z_\ell\in X$ for $\ell\in\{1,...,n-p\}$. Set
$$
\Gamma_i:=dr_{z_{1,i}}\wedge\cdots\wedge dr_{z_{n-p,i}},\qquad \Gamma:=dr_{z_1}\wedge\cdots\wedge dr_{z_{n-p}}.
$$
We know $\Gamma_i\rightarrow\Gamma$ strongly at almost every point \cite[Propositions 3.44 and 3.45]{Honda-15}. Moreover, the forms $\Gamma_i$ are uniformly bounded in $L^\infty$.

Using the defining identity for the Hodge star, we have
$$
\langle *_i\beta_i,\Gamma_i\rangle=\langle\beta_i\wedge\Gamma_i,v_i\rangle,
$$
pointwise almost everywhere. Since $\beta_i \rightharpoonup \beta$ weakly in $L^2$, \cite[ Proposition 3.48]{Honda-15} gives $\beta_i\wedge\Gamma_i\rightarrow\beta\wedge\Gamma$ weakly in $L^2$ almost everywhere. Applying \cite[Proposition 3.48]{Honda-15} again gives
$$
\langle *_i\beta_i,\Gamma_i\rangle=\langle\beta_i\wedge\Gamma_i,v_i\rangle\rightarrow\langle\beta\wedge\Gamma,v\rangle=\langle *\beta,\Gamma\rangle
$$
weakly as scalar functions and, using \cite[Corollary 3.18]{Honda-15}, this convergence holds everywhere. Since this holds for every family of distance-test forms $\Gamma_i$, \cite[Definition 3.42]{Honda-15} gives $*_i\beta_i\rightharpoonup *\beta$ weakly in $L^2$. 

Finally, if $\beta_i\rightarrow\beta$ strongly, and as  $*_i$ and $*$ are pointwise isometries almost everywhere, we have
$$
\|*_i\beta_i\|_{L^2(M_i)}=\|\beta_i\|_{L^2(M_i)}\rightarrow\|\beta\|_{L^2(X)}=\|*\beta\|_{L^2(X)}.
$$
Combining this with the weak convergence above and \cite[Proposition 3.66]{Honda-15}, $*_i\beta_i\rightarrow *\beta$ strongly in $L^2$.
\end{proof}

%Lemma: Transfer to Lott setting
\begin{lemma} \label{Lemma: sequential-moving-stokes}
Let $(M_i,g_i)\rightarrow_{\mathrm{GH}}(X,d)$ be a non-collapsed sequence of closed Riemannian $n$-manifolds, where $n\geq2$, with $\sec_{g_i}\geq\kappa$. Equip the spaces with their normalised measures $\nu_i$ and $\nu$. Fix $p\in\{0,...,n\}$, and let $\alpha_i\in C^\infty(\Lambda^pT^*M_i)$ satisfy
$$
\alpha_i\rightharpoonup\alpha
\quad\text{and}\quad
d\alpha_i\rightharpoonup\eta
$$
weakly in $L^2$, where $\alpha\in L^2(\Lambda^pT^*X)$ and $\eta\in L^2(\Lambda^{p+1}T^*X)$. Then
$
I_p\alpha\in\operatorname{Dom}(d^{\mathrm{wk}}_{L,p,X})$
and $d^{\mathrm{wk}}_{L,p,X}(I_p\alpha)=I_{p+1}\eta$. Here,
$$
I_p\colon L^2(\Lambda^pT^*X)\rightarrow\Omega^p_{L^2}(X)
$$
denotes the strong Gigli--Lott identification, see Theorem~\ref{Theorem: Lott-Gigli identification}.
\end{lemma}
\begin{proof}
We split the proof into the cases where $X$ is orientable or non-orientable.

Assume first that $X$ is orientable, and choose compatible orientations as in Lemma~\ref{Lemma: Hodge star convergence}. Fix $\varphi\in\Omega_{\Lip}^{n-p-1}(X)$, and set $\theta:=I_{n-p-1}^{-1}(\varphi)\in H_d^{1,2}(\Lambda^{n-p-1}T^*X)$.
By the strong differential identification in \cite{Tadman-Hodge-26}, $I_{n-p}(d^{\mathrm{st}}_{G,n-p-1}\theta) = d^{\mathrm{st}}_{L,n-p-1}\varphi$.
By \cite[Theorem 4.3]{Eliptic_Honda_18}, after passing to a subsequence, there exist $\theta_i\in C^\infty(\Lambda^{n-p-1}T^*M_i)$ such that $\theta_i \rightarrow \theta$ and $d\theta_i \rightarrow d^{\mathrm{st}}_{G,n-p-1}\theta$
strongly in $L^2$. Write $d\theta:=d^{\mathrm{st}}_{G,n-p-1}\theta$. Lemma~\ref{Lemma: Hodge star convergence} gives
$*_i\theta_i\rightarrow*\theta$
 and $*_id\theta_i\rightarrow*d\theta$ strongly in $L^2$.

Applying Stokes' theorem on $M_i$ and dividing by its volume gives
$$
0=\int_{M_i}
\left( \langle *_id\theta_i,\alpha_i\rangle +
(-1)^{n-p-1}\langle *_i\theta_i,d\alpha_i\rangle \right)\,d\nu_i.
$$
In both terms, one factor converges strongly in $L^2$ and the other converges weakly in $L^2$. Thus, by \cite[Proposition 3.61]{Honda-15}, we may pass to the limit and obtain
$$
0=\int_X
\left( \langle *d\theta,\alpha\rangle +
(-1)^{n-p-1}\langle *\theta,\eta\rangle \right)\,d\nu.
$$
Using the identifications $I_p$ and multiplying by $\mathcal H^n(X)$, we may rewrite the preceding equation as
$$
0=\int_{X^*} d\varphi\wedge I_p\alpha +
(-1)^{n-p-1}\varphi\wedge I_{p+1}\eta.
$$
Since $\varphi$ is arbitrary, this is the defining identity for Lott's weak exterior derivative \cite[Equation 2.12]{Lott_eigenvalues_18}. Hence, $I_p\alpha\in\operatorname{Dom}(d^{\mathrm{wk}}_{L,p,X})$ and $d^{\mathrm{wk}}_{L,p,X}(I_p\alpha)=I_{p+1}\eta$.

Now assume that $X$ is non-orientable. Consider the converging orientable double covers, with covering maps $\pi_i\colon\hat{M}_i\rightarrow M_i$ and $\pi\colon\hat{X}\rightarrow X$, as in Lemma~\ref{Lemma: Convergence of forms in covers}. Define $\hat{\alpha}_i:=\pi_i^*\alpha_i, \hat{\alpha}:=\pi^*\alpha$ and $\hat{\eta}:=\pi^*\eta$. Since pull-back commutes with the exterior derivative, that lemma gives
$\hat{\alpha}_i\rightharpoonup\hat{\alpha}$ and $d\hat{\alpha}_i=\pi_i^*(d\alpha_i)\rightharpoonup\hat{\eta}$ weakly in $L^2$. Applying the orientable case on the covers yields
$I_p^{\hat{X}}\hat{\alpha} \in\operatorname{Dom}(d^{\mathrm{wk}}_{L,p,\hat{X}})$ and $d^{\mathrm{wk}}_{L,p,\hat{X}}\bigl(I_p^{\hat{X}} \hat{\alpha}\bigr) = I_{p+1}^{\hat{X}}\hat{\eta}$. By the construction of $I_p$ in \cite{Tadman-Hodge-26}, first on Lipschitz forms and then by density, one has $I_p^{\hat{X}}(\pi^*w)=\pi^*(I_p^Xw)$, for every $w\in L^2(\Lambda^pT^*X)$.

Let $\varphi\in\Omega_{\Lip}^{n-p-1}(X;\mathcal O_X)$, where $\mathcal O_X$ denotes the orientation bundle of $X$. Let $\hat{\varphi} \in \Omega_{\Lip}^{n-p-1}(\hat{X})$ be the anti-invariant, i.e. $\tau^*\hat{\varphi}=-\hat{\varphi}$, lift of $\varphi$ to the orientation cover. The form $\hat{\varphi}$ is an anti-invariant form since $\varphi$ is twisted by $\mathcal{O}_X$. The weak Stokes identity on the cover gives
$$
0=\int_{\hat{X}^*} d\hat{\varphi}\wedge\pi^*(I^X_p\alpha)+
(-1)^{n-p-1}\hat{\varphi}\wedge\pi^*(I_{p+1}^X\eta).
$$
This integral is twice the corresponding integral of the twisted top-degree form on $X$. Therefore,
$$
0=\int_{X^*}d\varphi\wedge I^X_p\alpha + 
(-1)^{n-p-1}\varphi\wedge I^X_{p+1}\eta.
$$
Since $\varphi$ was arbitrary, this proves the required weak Stokes identity on $X$.
\end{proof}

%Corollary: combinging with previous corollary
\begin{corollary} \label{cor: Honda adaptation}
Let $(M_i,g_i)\rightarrow_{\mathrm{GH}}(X,d)$ be a non-collapsed sequence of closed Riemannian $n$-manifolds, where $n\geq2$, with $\sec_{g_i}\geq\kappa$. Equip the spaces with their normalised measures. Assume that $X$ is bi-Lipschitz homeomorphic to a closed smooth Riemannian manifold.

Fix $p\in\{0,...,n\}$, and let $\alpha_i\in C^\infty(\Lambda^pT^*M_i)$ satisfy
$$
\alpha_i\rightharpoonup\alpha
\quad\text{weakly in }L^2
\quad\text{and}\quad
\sup_i\lVert d\alpha_i\rVert_{L^2}<\infty.
$$
Then $\alpha\in H_d^{1,2}(\Lambda^pT^*X) = \operatorname{Dom}(d^{\mathrm{st}}_{G,p,X}) $ and $\bigl\lVert d^{\mathrm{st}}_{G,p,X}\alpha\bigr\rVert_{L^2}^2
\leq \liminf_{i\to\infty}\lVert d\alpha_i\rVert_{L^2}^2$.
\end{corollary}

\begin{proof}
For $p=n$, the assertion follows from the convention that $d^{\mathrm{st}}_{G,n,X}=0$ on $L^2(\Lambda^nT^*X)$. 

Suppose that $p<n$. Choose a subsequence $(i_j)$ such that 
$$
\lim_{j\to\infty}\lVert d\alpha_{i_j}\rVert_{L^2}^2 = \liminf_{i\to\infty}\lVert d\alpha_i\rVert_{L^2}^2.
$$
By \cite[Proposition 3.50]{Honda-15}, after passing to a further subsequence, there exists $\eta\in L^2(\Lambda^{p+1}T^*X)$ such that $d\alpha_{i_j} \rightharpoonup\eta$ weakly in $L^2$. Lemma~\ref{Lemma: sequential-moving-stokes} gives
$I_p\alpha\in\operatorname{Dom}(d^{\mathrm{wk}}_{L,p,X})$
and $d^{\mathrm{wk}}_{L,p,X}(I_p\alpha)=I_{p+1}\eta$. Since $X$ is bi-Lipschitz homeomorphic to a closed smooth Riemannian manifold, Corollary~\ref{cor:bilipschitz-manifold-domain} gives $d^{\mathrm{wk}}_{L,p,X} = d^{\mathrm{st}}_{L,p,X}$ with equality of domains. The strong differential identification in \cite{Tadman-Hodge-26} therefore yields $\alpha\in H_d^{1,2}(\Lambda^pT^*X)$ and $d^{\mathrm{st}}_{G,p,X}\alpha=\eta$. Finally, by \cite[Proposition 3.64]{Honda-15},
\begin{align*}
\bigl\lVert d^{\mathrm{st}}_{G,p,X}\alpha\bigr\rVert_{L^2}^2
=\lVert\eta\rVert_{L^2}^2 &\leq\liminf_{j\to\infty}\lVert d\alpha_{i_j}\rVert_{L^2}^2\\
&=\liminf_{i\to\infty}\lVert d\alpha_i\rVert_{L^2}^2.
\end{align*}
\end{proof}

\section{A Compactness Theorem}\label{Section: Compacness}

The aim of this section is to prove a compactness statement showing that given a sequence of uniformly bounded smooth $p$-forms in the $H_H^{1,2}$-norm, we can find a subsequence that converges strongly to some limit form, see Theorem~\ref{Theorem: Strong Rellich compactness}. This will be used in the proof of Theorem~\ref{Theorem: coexact convergence} just as Honda used \cite[Proposition 4.8]{Honda_Spec_Ricci_17} when proving $1$-form convergence along a non-collapsed sequence of closed Riemannian manifolds with bounded Ricci curvature \cite[Theorem 1.1 (v) and Theorem 4.9]{Honda_Spec_Ricci_17}.  We first show that via the bi-Lipschitz stability theorem, analogous to Perelman's topological stability theorem, given a sequence of forms across our sequence of Riemannian manifolds with a uniform lower sectional curvature bound, pulling each of them back to a common space, we still have a weakly convergent subsequence and we identify the limit with the pull-back of the limit form. Using this, we prove Theorem~\ref{Theorem: Strong Rellich compactness}.

We first recall the following fact we will rely on in the next proof. If we have an oriented smooth $n$-dimensional manifold $(M,g)$, an oriented $n$-dimensional Alexandrov space $(X,d)$, and an orientation-preserving bi-Lipschitz homeomorphism $F\colon M \rightarrow X$, then for any $v\in \Omega_{L^1}^n(X)$,
\begin{equation}\label{Equation: BiLip top forms}
    \int_X v = \int_MF^*v.
\end{equation}
See, for example \cite[Section 3.2.3]{Federer-69}, where one must use the fact that the Lipschitz manifold $X^*\subset X$ has full Hausdorff measure \cite{BGP_SCBB_1_92}.

\begin{lemma}\label{Lemma: weak convergence lemma}
    Let $(M_i,g_i)\rightarrow_{GH} (X,d)$ be a non-collapsed sequence of closed Riemannian manifolds with a uniform lower sectional curvature bound. Assume $w_i\in C^\infty(\Lambda^pT^*M_i)$ and $w\in L^2(\Lambda^pT^*X)$, such that $w_i \rightharpoonup w$ in $L^2$ and 
    $$
    \sup_i ( ||w_i||_{L^2}+||dw_i||_{L^2}) < \infty.
    $$
    Fix a manifold $(M_{i_0},g_{i_0})$ in the tail of the sequence  with $i_0$ sufficiently large so that $F_i\colon M_{i_0} \rightarrow M_i$, $F\colon M_{i_0} \rightarrow X$ are uniformly $L$-bi-Lipschitz maps provided by Theorem~\ref{Theorem: BL stability}. Then $F_i^*(w_i) \rightharpoonup F^*(I_pw)$ in $L^2$.
\end{lemma}
\begin{proof}
    Assume that $(X,d)$ is orientable. Let $a_i := F_i^*w_i$ and $A:= F^*(I_pw)$. As $F_i$ and $F$ are uniformly bi-Lipschitz we know that $a_i \rightharpoonup a$, for some $a \in L^2(\Lambda^pT^*M_{i_0})$, after possibly passing to a subsequence \cite[Proposition 3.50]{Honda-15}. We need to show that $a = F^*(I_p w)$. 
    Set $q=n-p$, and take a smooth test $q$-form on $(M_{i_0},g_{i_0})$ given by
    $$
\zeta := \varphi_0d\varphi_1\wedge ... \wedge d\varphi_q,
    $$
    with $\varphi_j \in C^{\infty}(M_{i_0})$. Define $f_{j,i} := \varphi_j \circ F_i^{-1}$, $f_j:= \varphi_j \circ F^{-1}$, $\beta_i:= f_{0,i}df_{1,i} \wedge ...\wedge df_{q,i}$ and $\beta:= f_0df_1\wedge ... \wedge df_q$. Straightforward computations imply that
    \begin{align*}
    \Lip(f_{j,i}) & \leq L \Lip(\varphi_j),\\
    \Lip(f_j)     & \leq L \Lip(\varphi_j),
    \end{align*}
    and
    $$
    f_{j,i}\circ F_i = \varphi_j=f_j\circ F.
    $$
    Isometrically embedding the spaces in the sequence  $(M_i,g_i)\rightarrow_{GH} (X,d)$ into a compact metric space $(Z,d_Z)$ realising the Gromov--Hausdorff convergence, as 
    $$
    \sup_{x\in M_{i_0}}(d_Z(F_i(x),F(x)))=\epsilon_i \rightarrow 0,
    $$
    we have $f_{j,i} \rightarrow f_j$ uniformly. The pull-back of the differentials seen in Lemma~\ref{lem:bilipschitz-invariance} gives $F_i^*\beta_i = \zeta$ and $F^*I_q\beta = \zeta$. Now, by using Lemma~\ref{Lemma: Hodge star convergence} and \cite[Corollary 6.20]{Honda-orientablility}, we see that 
    \begin{equation}\label{Equation: Weak convergence lemma equation 1}
\int_{M_i} \langle *_iw_i, \beta_i\rangle \ d\nu_i \rightarrow  \int_{X} \langle *w, \beta\rangle \ d\nu.
    \end{equation}
    As $\mathcal{H}^n(M_i)\rightarrow \mathcal{H}^n(X) > 0$ \cite[Theorem 10.8]{BGP_SCBB_1_92}, and using the definition of the Hodge star map on $M_i$ and $X$, we see that 
    $$
\int_{M_i} w_i\wedge \beta_i \rightarrow \int_X I_p(w) \wedge I_q\beta.
    $$
    Thus, applying the isometry $I_n$ and using \eqref{Equation: BiLip top forms}, we obtain 
    $$
\int_{M_{i_0}} a_i \wedge \zeta \rightarrow \int_{M_{i_0}} A \wedge \zeta.
    $$
    So far, we have only tested against test forms defined in the same way as $\zeta$ has. Note that any smooth form is a finite linear combination of elements of the form $\zeta$, and smooth $q$-forms are dense in $L^2(\Lambda^qT^*M_{i_0})$. For any $\tau \in L^2(\Lambda^{n-p}T^*M_{i_0})$, we may find $\tau_j \in C^\infty(\Lambda^{n-p}T^*M_{i_0})$ such that $\tau_j \rightarrow \tau$ in $L^2$. Then
    \begin{align*}
        \left| \int_{M_{i_0}} (a_i -A) \wedge \tau \right| &\leq  \left|\int_{M_{i_0}} \langle a_i-A, *_{M_{i_0}} \tau_j\rangle \right| + ||a_i-A||_{L^2}||\tau_j - \tau||_{L^2} 
        \longrightarrow 0.
    \end{align*}
    Therefore,
    $$
\int_{M_{i_0}} (a_i -A) \wedge \tau \rightarrow 0.
    $$
    This proves the claim for the orientable setting.
    
    For the non-orientable setting, lift to the orientable double covers, use the orientable case, then one can descend to gain the desired conclusion (see the proof of Lemma~\ref{Lemma: sequential-moving-stokes}). 
\end{proof}

\begin{thm}\label{Theorem: Strong Rellich compactness}
Let $(M_i,g_i)\rightarrow_{\mathrm{GH}}(X,d)$ be a non-collapsed sequence of closed Riemannian $n$-manifolds with $\sec_{g_i}\geq\kappa$. Fix $p\in\{0,...,n\}$. Let $w_i\in C^\infty(\Lambda^pT^*M_i)$ satisfy
$$
\sup_i\left(
||w_i\|^2_{L^2(M_i)} + || dw_i||^2_{L^2(M_i)} + ||\delta_iw_i||_{L^2(M_i)}^2
\right)<\infty,
$$
where $\delta_i$ denotes the co-differential on $M_i$. Then there exist a subsequence $(i_j)$ and $w\in L^2(\Lambda^pT^*X)$ such that $w_{i_j}\rightarrow w$ strongly in $L^2$.
\end{thm}
\begin{proof}
    Appealing to \cite[Proposition 3.50]{Honda-15}, we know that we have some subsequence such that $w_i \rightharpoonup w$ in $L^2$. Thus it suffices to show that the $L^2$ norms converge \cite[Proposition 3.66]{Honda-15}. 
    
    First, assume that $(X,d)$ is orientable. Thanks to \cite{Mohammad-Alattar}, there exist uniformly bi-Lipschitz maps $F_i\colon M_{i_0} \rightarrow M_i$, $F\colon M_{i_0} \rightarrow X$ for sufficiently large $i_0$. Thanks to Lemma~\ref{Lemma: weak convergence lemma}, we have $F_i^*w_i \rightharpoonup F^*I_pw$, and $F^*_i(*_iw_i)\rightharpoonup F^*(I_{n-p}(*w))$, where we have used Lemma~\ref{Lemma: Hodge star convergence} for the latter convergence. Now, we can appeal to \cite[Theorem 3.3]{Chen-Li_18}, using the test function $1$, to obtain 
    $$
\int_{M_{i_0}} F_i^*(w_i) \wedge F_i^*(*_iw_i) \rightarrow \int_{M_{i_0}} F^*(I_pw) \wedge F^*(I_{n-p}(*w)).
    $$
    Setting $V_i := \mathcal{H}^n(M_i), V := \mathcal{H}^n(X)$, and using \eqref{Equation: BiLip top forms}, we see that 
    \begin{align*}
    V_i||w_i||^2_{L^2} &= \int_{M_i} w_i \wedge *_iw_i, \\
    &= \int_{M_{i_0}} F_i^*(w_i) \wedge F_i^*(*_iw_i), \\
    &\rightarrow \int_{M_{i_0}} F^*(I_p(w)) \wedge F^*(I_{n-p}(*w)), \\
    &= V||w||^2_{L^2}.
    \end{align*}
    Since $V_i\rightarrow V>0$ \cite[Theorem 10.8]{BGP_SCBB_1_92}, we obtain the statement. 
    
    If $(X,d)$ is non-orientable, again lift to the orientable double covers, use Lemma~\ref{Lemma: Convergence of forms in covers}, the orientable case, and descend as in the proof of Lemma~\ref{Lemma: sequential-moving-stokes}.
\end{proof}

\section{Stability of kernel orthogonality}\label{Section: Kernel stability}

As mentioned in the introduction, we first prove eigenvalue convergence for the coexact forms. To do this, we need to make sure that sequences of smooth coexact forms remain coexact in the limit. This is the statement of Lemma~\ref{Lemma: stability of orthoganality to kernel} and what we aim to show in this section. We first prove that a sequence of an $L^2$-orthonormal bases of harmonic forms converges, after passing to a subsequence, to an $L^2$-orthonormal basis of harmonic forms in the limit. 

\begin{lemma}\label{Lemma: harmonic forms convergence}
    Let $(M_i,g_i)\rightarrow_{\mathrm{GH}}(X,d)$ be a non-collapsed sequence of closed Riemannian $n$-manifolds with $\sec_{g_i}\geq\kappa$. Let $h_{1,i},...,h_{b,i}$ be an $L^2$-orthonormal basis of the harmonic forms $\mathcal{H}^p(M_i)$ on $M_i$. Then there exists a subsequence and an $L^2$-orthonormal basis $h_1,...,h_b$ of the harmonic forms on $X$ such that $h_{a,i}\rightarrow h_a$ strongly in $L^2$ for all $a=1,...,b$.
\end{lemma}
\begin{proof}
    Set $\mathcal{H}^p(X)=\ker \Delta_{G,p}^{\abs,\strong}$. Stability of kernels of Laplacians provides us with the fact that the dimension of the space of harmonic forms in the tail of the sequence and the limit are the same \cite{Tadman-Hodge-26}. As $h_{a,i}$ are smooth, orthonormal and by definition are closed and coclosed, we can use Theorem~\ref{Theorem: Strong Rellich compactness} to get a subsequence of the forms that converge strongly in $L^2$. Via Lemma~\ref{Lemma: sequential-moving-stokes}, $I_ph_a \in \Dom(d_{L,p,X}^{\weak})$ and $d_{L,p,X}^{\weak}(I_ph_a)=0$. Thus the domain identifications  in Corollary~\ref{cor:bilipschitz-manifold-domain} give $h_a \in \ker d_{G,p}^{\strong}$, and \cite[Corollary 4.4]{Eliptic_Honda_18} gives $\delta_{G,p}h_a=0$. Hence, $h_a \in \mathcal{H}^p(X)$. Finally, using \cite[Proposition 3.61]{Honda-15}, we see that 
    $$
\langle h_a,h_c\rangle = \lim_i \langle h_{a,i}, h_{c,i}\rangle = \delta_{ac},
    $$
    thus proving the statement.
\end{proof}

We can now prove the following lemma, which we will use in the proof of Theorem~\ref{Theorem: coexact convergence}.

\begin{lemma}\label{Lemma: stability of orthoganality to kernel}
    Let $(M_i,g_i)\rightarrow_{GH} (X,d)$ be a non-collapsed sequence of closed Riemannian $n$-manifolds with $\sec_{g_i}\geq \kappa$. Fix $p\in \{ 0,...,n\}$. If $w_i \in (\ker d_{p,i})^\perp$ and $w_i\rightharpoonup w$ in $L^2$, then $w\in (\ker d_{G,p,X}^{\strong})^\perp$.
\end{lemma}
\begin{proof}
    We first consider the case $1\leq p \leq n-1$. Let $\varphi_i \in \Dom(d_{i,p-1})$. As $d^2=0$, for $w_i \in (\ker d_{p,i})^\perp$, $\langle w_i, d_{i,p-1} \varphi_i \rangle_{L^2} =0$. Thus $w_i \in \Dom(\delta_{i,p}), \delta_{i,p}w_i=0$. Using \cite[Corollary 4.4]{Eliptic_Honda_18}, we have $\delta_{G,p}w=0$, and thus $w\in (\mathrm{Im}(d_{p-1}))^\perp$. 
    
    Further, $w \perp \mathcal{H}^p(X)$. Indeed, via stability of kernels \cite{Tadman-Hodge-26}, choose an orthonormal basis $h_{1,i},...,h_{b,i}$ of $\mathcal{H}^p(M_i)$. Via Lemma~\ref{Lemma: harmonic forms convergence} $h_{a,i}\rightarrow h_a \in \mathcal{H}^p(X)$ strongly in $L^2$. By definition, $h_{a,i} \in \mathcal{H}^p(M_i) \subseteq \ker(d_{p,i})$. Thus $\langle w_i, h_{a,i}\rangle =0$. Since $w_i \rightharpoonup w$ and $h_{a,i} \rightarrow h_{a}$, via \cite[Proposition 3.61]{Honda-15}, we have $\langle w,h_a\rangle = \lim_i \langle w_i,h_{a,i}\rangle =0$. As $h_1,...,h_b$ span $\mathcal{H}^p(X)$, we obtain the claim. Finally, $\ker(d_{G,p,X}^{\strong}) = \mathrm{Im}(d_{X,G,p-1}^{\strong}) \oplus \mathcal{H}^p(X)$ is an orthogonal decomposition, thus $w \perp \ker(d_{G,p,X}^{\strong})$. Note that we have used that the range of $d_{p-1}$ is closed \cite{Tadman-Hodge-26}.

    The case $p=0$ follows immediately. Indeed, since the spaces are connected and the kernel is one-dimensional (consisting of constant functions), and constant functions converge strongly to constant functions on the limit, the desired conclusion follows. In the case $p=n$, the kernel is $L^2(\Lambda^nT^*X)$, so the assumption that $w_i$ is orthogonal to the kernel implies that $w_i =0$, and thus we also get $w=0$, proving the statement.
\end{proof}

\section{Proof of Theorem~\ref{Main Theorem}} \label{Section: Proof of Main theorems}

Before proving Theorem~\ref{Main Theorem}, we first prove the following theorem for coexact eigenvalues. Theorem~\ref{Main Theorem} will follow by extending to all eigenvalues of the strong abstract Hodge Laplacian, which coincides with the weak abstract Hodge Laplacian as we saw in Corollary~\ref{cor:bilipschitz-manifold-domain}.

\begin{thm}\label{Theorem: coexact convergence}
    Let $(M_i,g_i)\rightarrow_{\mathrm{GH}}(X,d)$ be a non-collapsed sequence of closed Riemannian $n$-manifolds with $\sec_{g_i}\geq\kappa$. Fix $p\in \{0,...,n-1\}$ and let $\mu_k^p(M_i)$ and $\mu_k^{p,\strong}(X)$ denote the coexact $p$-form eigenvalues from the Hodge Laplacian on $M_i$ and the strong abstract Hodge Laplacian on $X$, respectively. Then 
    $$
\mu_k^p(M_i) \rightarrow \mu_k^{p,\strong}(X).
    $$
\end{thm}
\begin{proof}
    We split the proof into two parts, upper semi-continuity and lower semi-continuity. Let us first prove
    \begin{equation}\label{equation: upper semi-continuity}
    L:= \limsup_{i\rightarrow \infty} \mu_k^p(M_i) \leq \mu_k^{p,\strong}(X).
    \end{equation}
    After passing to a subsequence and relabelling, we may assume that $\mu_k^p(M_i) \rightarrow L$. Let $\psi_1,...,\psi_k$ be $L^2$-orthonormal coexact eigenforms in $H^{1,2}_d(\Lambda^pT^*X)$, corresponding to the first $k$ coexact eigenvalues. Applying \cite[Theorem 4.3]{Eliptic_Honda_18} to each $\psi_a$ for $a=1,...,k$, and possibly passing to a further subsequence, we can find $\psi_{a,i}\in C^\infty(\Lambda^pT^*M_i)$ such that $\psi_{a,i} \rightarrow \psi_a$ and $d_{p,i}\psi_{a,i} \rightarrow d_{G,p,X}^{\strong}\psi_a$, for all $a=1,...,k$. These approximating forms may not be coexact. Via the Hodge decomposition, we may project $\psi_{a,i}$ to $(\ker d_{p,i})^\perp$. Let the projected form be denoted $v_{a,i}$. This form is smooth, coexact, has finite energy, and $d_{p,i}v_{a,i} = d_{p,i}\psi_{a,i}$. Now, using Theorem~\ref{Theorem: Strong Rellich compactness} and possibly passing to a subsequence, we have that $v_{a,i}\rightarrow v_a$ strongly in $L^2$. We will show that $v_a = \psi_a$. Indeed, thanks to Lemma~\ref{Lemma: stability of orthoganality to kernel}, we know that $v_a\in (\ker d_{G,p,X}^{\strong})^{\perp}$. Further, we have $\psi_{a,i} - v_{a,i} \rightarrow \psi_a - v_a$ strongly, and $d_{p,i}(\psi_{a,i} - v_{a,i}) =0$. Applying Corollary~\ref{cor: Honda adaptation} gives $\psi_a - v_a \in \ker d_{G,p,X}^{\strong}$. Therefore, $v_a = \psi_a$, and we have $v_{a,i} \rightarrow \psi_{a}$ and $dv_{a,i} \rightarrow d_{G,p,X}^{\strong}\psi_{a}$ strongly in $L^2$. The remainder of the proof of \eqref{equation: upper semi-continuity} follows as in \cite[Theorem 4.9]{Honda_Spec_Ricci_17}.

    We now prove the following:
    \begin{equation}\label{Equation: Lower semi-continuity}
        \mu_k^{p,\strong} (X) \leq \liminf_{i\rightarrow \infty} \mu_k^p(M_i).
    \end{equation}
    If $\liminf_i \mu_k^p(M_i) = \infty$, we are done, so we may pass to a subsequence and assume that $\mu_k^{p}(M_i) \rightarrow \liminf_i \mu_k^p(M_i) < \infty$. Take $w_{1,i},...,w_{k,i} \in C^\infty(\Lambda^pT^*M_i)$ orthonormal, coexact eigenforms corresponding to the first $k$ coexact eigenvalues. Applying Theorem~\ref{Theorem: Strong Rellich compactness}, after possibly passing to a subsequence, each $w_{a,i}\rightarrow w_a$, for $a=1,...,k$. Furthermore, via Lemma~\ref{Lemma: stability of orthoganality to kernel}, we know that $w_a\in (\ker d_{G,p,X}^{\strong})^\perp$. As $w_{1,i},...,w_{k,i}$ are orthonormal, it is easy to check that $w_1,...,w_k$ are also. 

    For any $(c_1,...,c_k) \in \mathbb{R}^k$, define $w_i(c) := \sum_{a=1}^k c_aw_{a,i}$, and $w(c) := \sum_{a=1}^k c_aw_{a}$. Then $w_i(c)\rightarrow w(c)$ strongly in $L^2$, and Corollary~\ref{cor: Honda adaptation} gives $w(c) \in \Dom(d_{G,p,X}^{\strong})$ and 
    $$
||d_{G,p,X}^{\strong}w(c)||_{L^2}^2 \leq \liminf_{i\rightarrow \infty} || d_{p,i} w_i(c)||^2_{L^2} \leq \left( \liminf_{i\rightarrow \infty}\mu_k^p(M_i)\right)||w(c)||^2_{L^2}.
    $$
    The proof follows again as in \cite[Theorem 4.9]{Honda_Spec_Ricci_17}.

    Combining \eqref{equation: upper semi-continuity} and \eqref{Equation: Lower semi-continuity} gives the result.
\end{proof}

We can now prove the main theorem. The only needed inputs are Theorem~\ref{Theorem: coexact convergence}, \cite[Corollary D]{Tadman-Hodge-26} and the spectral decomposition, cf. \eqref{Equation: Spectral union}.

%Proof of Main Theorem
\subsection*{Proof of Theorem~\ref{Main Theorem}}
Recall that, for a closed $n$-dimensional Alexandrov space $(Y,h)$ we have the following decomposition:
\begin{equation}\label{Equation: Spectral union}
\mathrm{Spec}_{>0}(\Delta_{Y,G,p}^{\abs,\strong})= \mathrm{Coexact}_{>0}(\Delta_{Y,G,p}^{\abs,\strong}) \  \bigsqcup \ \mathrm{Coexact}_{>0}(\Delta_{Y,G,p-1}^{\abs,\strong}),
\end{equation}
counting multiplicities, see for example \cite[Equation 6.2]{Tadman-Hodge-26}. Using Theorem~\ref{Theorem: coexact convergence}, we know that the $p$ and $p-1$-coexact spectra converge, and for sufficiently large $i$, we have that the multiplicities of zeros stabilise, see \cite{Tadman-Hodge-26}. Thus all eigenvalues converge. 
\qed

The convergence of Hodge quadratic forms may also be considered in the sense of Mosco convergence. Using the framework of Kuwae–Shioya \cite{Kuwae_Shioya_conv_spec_structures_03}, we obtain the following equivalent formulations of compact spectral convergence under the assumptions of Theorem A. Related results for scalar Laplacians and their associated quadratic forms can be found in \cite{Ambrosio-Honda-18, Kuwae_Shioya_conv_spec_structures_03}. We thank Shouhei Honda for pointing this out to us.

%Cor: Mosco convergence cor
\begin{corollary}\label{Cor: Mosco convergence}
    Let $(M_i,g_i)\rightarrow_{\mathrm{GH}}(X,d)$ be a non-collapsed sequence of closed Riemannian $n$-manifolds with $\sec_{g_i}\geq\kappa$. Let $p\in \{0,...,n\}$, $w_i\in L^2(\Lambda^pT^*M_i)$ and $w\in L^2(\Lambda^pT^*X)$. Then the following hold:
    \begin{itemize}
        \item[(1)] The Hodge quadratic forms on $M_i$ converge compactly in the sense of Mosco to $Q^{\mathrm{abs,st}}_{G,p}$ on $X$. Thus, the forms converge compactly in the sense of Kuwae–Shioya \cite[Definition 2.13]{Kuwae_Shioya_conv_spec_structures_03};
        
        \item[(2)] For every $\alpha>0$, if $w_i\rightharpoonup w$ weakly in $L^2$, then
        $$
        \bigl(\alpha+\Delta_{p}(M_i)\bigr)^{-1}w_i
        \longrightarrow
        \bigl(\alpha+\Delta^{\mathrm{abs,st}}_{X,G,p}\bigr)^{-1}w
        $$
        strongly in $L^2$;

        \item[(3)] For every $t>0$, if $w_i\rightharpoonup w$ weakly in $L^2$, then
        $e^{-t\Delta_{p}(M_i)}w_i \longrightarrow e^{-t \Delta^{\mathrm{abs,st}}_{X,G,p}}w$
        strongly in $L^2$;

        \item[(4)] For every $k\in\mathbb{N}$,
        $$
        \lambda_k^p(M_i)\longrightarrow\lambda_k^{p,\mathrm{st}}(X).
        $$
        Moreover, for any choice of $L^2$-orthonormal eigen-bases $\{u_{k,i}\}_{k\geq 1}$ of $\Delta_p(M_i)$, ordered by eigenvalue, every subsequence admits a further subsequence such that $u_{k,i}\rightarrow u_k$ strongly in $L^2$ for every fixed $k$, where $\{u_k\}_{k\geq 1}$ is an $L^2$-orthonormal eigen-basis of $\Delta^{\mathrm{abs,st}}_{X,G,p}$ corresponding to the eigenvalues $\lambda_k^{p,\mathrm{st}}(X)$.

    \end{itemize}
\end{corollary}

\begin{proof}
For $n=1$, the result follows from scalar compact spectral convergence \cite[Section 3.5]{Kuwae_Shioya_conv_spec_structures_03}, since the Hodge star identifies the function and $1$-form Laplacians, and Lemma~\ref{Lemma: Hodge star convergence} gives the corresponding convergence of forms. We may therefore assume $n\geq 2$.

We first establish (4). By Theorem~\ref{Main Theorem}, the eigenvalues converge for every $k$. Let $\{u_{k,i}\}_{k\geq 1}$ be an $L^2$-orthonormal basis of eigenforms of $\Delta_p(M_i)$, ordered by eigenvalue. For each fixed $k$, we have
$$
\|u_{k,i}\|_{L^2}^2+\|du_{k,i}\|_{L^2}^2
+\|\delta_i u_{k,i}\|_{L^2}^2
=1+\lambda_k^p(M_i).
$$
Since the eigenvalues converge, the right-hand side is uniformly bounded. Thus, by Theorem~\ref{Theorem: Strong Rellich compactness}, every subsequence admits a further subsequence along which $u_{k,i}$ converges strongly in $L^2$. Applying a diagonal argument, we may assume that this holds simultaneously for every fixed $k$, with limits $u_k$. Since the eigenforms are orthonormal, their limits are also orthonormal.

Corollary~\ref{cor: Honda adaptation} and \cite[Corollary 4.4]{Eliptic_Honda_18} imply that $u_k$ belongs to the form domain of $Q^{\mathrm{abs,st}}_{G,p}$ and
$$
Q^{\mathrm{abs,st}}_{G,p}(u_k)
\leq \liminf_{i\to\infty}
\left(\|du_{k,i}\|_{L^2}^2+
\|\delta_i u_{k,i}\|_{L^2}^2\right)
=\lambda_k^{p,\mathrm{st}}(X).
$$
We now argue by induction on $k$. Since $u_k$ is orthogonal to $u_1,...,u_{k-1}$, the min--max principle gives
$$
Q^{\mathrm{abs,st}}_{G,p}(u_k)
\geq\lambda_k^{p,\mathrm{st}}(X),
$$
provided that $u_1,...,u_{k-1}$ are eigenforms corresponding to the first $k-1$ eigenvalues. Equality therefore holds, and $u_k$ is an eigenform corresponding to $\lambda_k^{p,\mathrm{st}}(X)$. Since the eigenvalues converge counting multiplicities, the limiting eigenforms form an $L^2$-orthonormal basis. This establishes (4).

We now show that (4) implies compact convergence of the spectral projections. Fix $a<b$ outside the spectrum of $\Delta^{\mathrm{abs,st}}_{X,G,p}$. By (4), the corresponding spectral subspaces have the same dimension for all sufficiently large $i$.

Choose orthonormal eigenforms spanning these subspaces. By (4), every subsequence admits a further subsequence along which these eigenforms converge strongly in $L^2$ to an orthonormal basis of the corresponding limiting spectral subspace. Consequently, by \cite[Proposition 3.61]{Honda-15}, if $w_i\rightharpoonup w$ weakly in $L^2$, then
$$
E_i((a,b])w_i\longrightarrow E_X((a,b])w
$$
strongly in $L^2$, where $E_i$ and $E_X$ denote the respective spectral projections. Since the limiting projection is independent of the chosen subsequence, convergence holds along the original sequence.

By \cite[Theorem 2.4]{Kuwae_Shioya_conv_spec_structures_03}, compact convergence of the spectral projections implies (1)--(3), which are equivalent. Conversely, each of these assertions implies (4) by \cite[Corollary 2.5]{Kuwae_Shioya_conv_spec_structures_03}.
\end{proof}

%Section : Proof of Corollaries
\section{Proof of Corollaries~\ref{Cor: Uniform first eigenvalue bound} and \ref{Corollary: 1-forms}}\label{Section: Proof of corollaries}

\subsection*{Proof of Corollary~\ref{Cor: Uniform first eigenvalue bound}}
    The class of closed Riemannian $n$-manifolds with a lower volume bound $v>0$, sectional curvature bounded below by $\kappa$ and upper diameter bound $D$ is pre-compact in the Gromov--Hausdorff topology. We know that any limit is an Alexandrov space, and via Perelman's stability theorem \cite{Perelman-SCBB_2_94, Kapovitch-stability-07}, we have stability of the multiplicity of the eigenvalue $0$ for sufficiently large $i$ \cite{Tadman-Hodge-26}. Theorem~\ref{Main Theorem} gives convergence of the first positive eigenvalue in every degree. If the statement of Corollary~\ref{Cor: Uniform first eigenvalue bound} were false, then there would exist some first eigenvalue converging to $0$. Passing to some convergent subsequence gives a contradiction as the first eigenvalue is positive.   
\qed
\\

Using an identical argument to the one above, however assuming that no such upper bound exists, constructing a convergent sequence and getting a contradiction using the fact that the $k$-th eigenvalue of the limit is finite \cite{Tadman-Hodge-26}, we obtain the following statement.

%Corollary: Upper bound on Eigenvalues
\begin{corollary}\label{Corollary: Upper eigenvalue estimates}
    Let $(M,g)$ be an $n$-dimensional closed Riemannian manifold with sectional curvature bounded below by $\kappa$, diameter bounded above by $D$ and volume bounded below by $v$. Then for every $0 \leq p\leq n$ and $k\in \mathbb{N}$
    $$
\lambda_k^p\leq C(n,\kappa,p,D,v,k).
    $$
\end{corollary}
\begin{remark}
We note that the fact that the eigenvalues are bounded above depending on geometric quantities, observed in Corollary~\ref{Corollary: Upper eigenvalue estimates}, has also been shown in \cite{Lott_eigenvalues_18, Tadman-Hodge-26} with different methods.
\end{remark}

Corollary~\ref{Corollary: 1-forms} is an immediate consequence of Theorem~\ref{Main Theorem} and the following Proposition.

\begin{prop}
\label{Prop:degree-one-form-domain}
Let $(M_i,g_i) \rightarrow_{GH} (X,d)$ be a non-collapsed sequence of closed $n$-dimensional Riemannian manifolds with a uniform lower sectional curvature bound $\kappa$, converging to an Alexandrov space $(X,d)$. Then $H_H^{1,2}(T^*X) = H_d^{1,2}(T^*X)\cap\operatorname{Dom}((d_{G,0}^{\strong})^*)$. In particular, $ \Delta_{H,1} = \Delta^{\mathrm{\abs,st}}_{G,1}$,
as non-negative self-adjoint operators on $L^2(T^*X)$.
\end{prop}

\begin{proof}
The inclusion $H_H^{1,2}(T^*X) \subseteq H_d^{1,2}(T^*X)\cap\operatorname{Dom}((d_{G,0}^{\strong})^*)$ is immediate \cite[Section 6.4]{Gigli_lectures_20}. Thus we need to prove only $H_d^{1,2}(T^*X)\cap\operatorname{Dom}((d_{G,0}^{\strong})^*) \subseteq H_H^{1,2}(T^*X)$. By \cite[Lemma 4.3]{Tadman-Hodge-26}, we know that $E := \mathrm{Im}(d_{G,0}^{\strong})$ is closed. We thus have the  decomposition
$$
L^2(T^*X) = \mathrm{Im}(d_{G,0}^{\strong}) \oplus C,
$$
where $C := (\mathrm{Im}(d_{G,0}^{\strong}))^\perp = \mathrm{ker}(\delta_1)$. Let $P_C\colon L^2(T^*X)\rightarrow C$ denote the orthogonal projection. We first show that 
$$
E\cap\operatorname{Dom}(\delta_1) \subseteq H_H^{1,2}(T^*X).
$$
Indeed, let $\eta \in E\cap\operatorname{Dom}(\delta_1)$. Then there exists some $f\in \mathrm{Dom}(\Delta_0)$, with $\eta = df$ and $\Delta_0f = \delta_1df$. Using the same approximation as in \cite[Corollary 6.2.23]{Gigli_lectures_20}, we can find $f_i\in \mathrm{Test}^\infty(X)$, such that $f_i\rightarrow f$, and $\Delta_0f_i\rightarrow\Delta_0f$, strongly in $L^2$. We also have
$$
||d(f_i-f)||_{L^2}^2 = \langle\Delta_0(f_i-f), f_i-f\rangle_{L^2} \rightarrow 0.
$$
As $X$ is compact, $1\in \mathrm{Test}^\infty(X)$ and $df_i\in\mathrm{TestForm}^1(X)$. Therefore, $df \in H_H^{1,2}(T^*X)$. 

We will now show 
$$
H_d^{1,2}(T^*X)\cap C \subseteq H_H^{1,2}(T^*X).
$$
Let $\tau \in \mathrm{TestForm}^1(X)$, and set $g := \delta_1\tau$. Then we have $\langle g,1\rangle_{L^2}=0$. Thus $g$ has mean zero, and by connectedness and compactness, there exists a unique mean-zero $u \in \Dom(\Delta_0)$ with $\Delta_0u =g$ \cite[Theorem 1.1]{Eliptic_Honda_18}. For every $h\in H^{1,2}(X)$, we have 
$$
\langle \tau - du,dh\rangle =0,
$$
so $\tau - du \in C$. As $du \in E$, we have that $P_C\tau =\tau - du$. Thus, $du \in E \cap \Dom(\delta_1)$, and by the first claim $du \in H_H^{1,2}(T^*X)$. Since $\tau \in \mathrm{TestForm}^1(X)$, we have that
$$
P_C\tau=\tau-du\in H_H^{1,2}(T^*X).
$$
Furthermore,
$$
\delta_1P_C\tau=0
\qquad\text{and}\qquad
dP_C\tau=d\tau,
$$
where the latter equality follows from $d^2u=0$ \cite[Proposition 6.4.5]{Gigli_lectures_20}. Take any $\eta \in H_d^{1,2}(T^*X) \cap C$. By definition, there exist $\tau_i \in \mathrm{TestForm}^1(X)$, with $\tau_i \rightarrow\eta$ in $H_d^{1,2}$. As $P_C$ is a bounded orthogonal projection, we have $P_C\tau_i \rightarrow\eta$, and $P_C\tau_i \in H_H^{1,2}(T^*X)$. Furthermore, $d(P_C\tau_i)=d\tau_i \rightarrow d\eta$, and $\delta_1(P_C\tau_i) =0 = \delta_1\eta$. Therefore, $P_C\tau_i \rightarrow \eta$ in $H_H^{1,2}$, and as $H_H^{1,2}(T^*X)$ is closed in the Hodge norm $\eta \in H_H^{1,2}(T^*X)$. 

Finally, let $w \in H_d^{1,2}(T^*X)\cap\operatorname{Dom}((d_{G,0}^{\strong})^*)$. By the decomposition $w = w_E + w_C$ and since $w_E \in H_d^{1,2}(T^*X)$, then $w_C = w-w_E \in H_d^{1,2}(T^*X)$. As $w_C \in C$, $w_C \in H_H^{1,2}(T^*X)$ by the above. Note further that $w_C\in \Dom(\delta_1)$, so $w_E = w-w_C \in \Dom(\delta_1)$, and $w_E \in E \cap \Dom(\delta_1)$. We showed earlier this gives $w_E \in H_H^{1,2}(T^*X)$, giving the required inclusion.

Now, as $H_H^{1,2}(T^*X) = H_d^{1,2}(T^*X)\cap\operatorname{Dom}((d_{G,0}^{\strong})^*)$ and Gigli's Hodge form and the strong abstract Hodge form are both given by the same bilinear form, see Section~\ref{Section: Prelim}, the two closed quadratic forms are identical. By uniqueness of the self-adjoint operator associated with a closed non-negative quadratic form, we conclude that $\Delta_{H,1} =\Delta^{\mathrm{\abs,st}}_{G,1}$.
\end{proof}

\printbibliography

\end{document}